\def\VersionDateTime{04/December/2026}

\documentclass[11pt, leqno]{amsart}
\usepackage{amscd, amsmath, amssymb, amsfonts}
\numberwithin{equation}{section}

\usepackage{iftex}
\ifpdf
\else
  \PassOptionsToPackage{dvipdfmx}{hyperref}
  \PassOptionsToPackage{dvipdfmx}{graphicx}
  \PassOptionsToPackage{dvipdfmx}{xcolor} 
  \PassOptionsToPackage{dvipdfmx}{xy}  
\fi

\usepackage{latexsym}
\usepackage{mathrsfs}

\usepackage{fullpage}
\usepackage{microtype}
\usepackage{colonequals}

\usepackage{url} 

\newtheorem{Theorem}{Theorem}[section]
\newtheorem{Proposition}[Theorem]{Proposition}
\newtheorem{Lemma}[Theorem]{Lemma}
\newtheorem{Corollary}[Theorem]{Corollary}

\theoremstyle{definition}
\newtheorem{Definition}[Theorem]{Definition}
\newtheorem{Terminology}[Theorem]{Terminology}
\newtheorem{Remark}[Theorem]{Remark}
\newtheorem{Example}[Theorem]{Example}

\newcommand{\KK}{{\mathbb{K}}}

\newcommand{\TT}{{\mathbb{T}}}

\newcommand{\ZZ}{{\mathbb{Z}}}
\newcommand{\QQ}{{\mathbb{Q}}}
\newcommand{\RR}{{\mathbb{R}}}
\newcommand{\CC}{{\mathbb{C}}}
\newcommand{\PP}{{\mathbb{P}}}
\newcommand{\OO}{{\mathcal{O}}}

\newcommand{\Hom}{\operatorname{\operatorname{Hom}}}

\newcommand{\Ker}{{\operatorname{Ker}}}

\newcommand{\rank}{\operatorname{rank}}
\newcommand{\rest}[2]{\left.{#1}\right\vert_{{#2}}}  

\newcommand{\an}{{\operatorname{an}}}
\newcommand{\Supp}{\operatorname{Supp}}
\newcommand{\trop}{\operatorname{trop}}

\newcommand{\val}{\operatorname{val}}
\newcommand{\Trop}{\operatorname{Trop}}

\newcommand{\zero}{\operatorname{div}}

\newcommand{\Proof}{{\sl Proof.}\quad}
\newcommand{\QED}{{\unskip\nobreak\hfil\penalty50\quad\null\nobreak\hfil
{$\Box$}\parfillskip0pt\finalhyphendemerits0\par\medskip}}
\newcommand{\QEND}{{\unskip\nobreak\hfil\penalty50\quad\null\nobreak\hfil
{$\diamond$}\parfillskip0pt\finalhyphendemerits0\par\medskip}}

\newcommand{\ndot}{\raisebox{.4ex}{.}}

\begin{document}


\title{Tropical algebraic dimensions}
\author{Shu Kawaguchi}
\address{Department of Mathematics, 
Kyoto University, Kyoto, 606-8502, Japan}
\email{kawaguch@math.kyoto-u.ac.jp}
\author{Kazuhiko Yamaki}
\address{Mathematical Institute, 
Tohoku University, Sendai, 980-8578, Japan}
\email{kazuhiko.yamaki.d6@tohoku.ac.jp}
\date{\VersionDateTime}


\begin{abstract}
Translating algebraic independence into tropical language yields the notion of 
tropical algebraic independence. Using this, we introduce the notion of tropical algebraic dimensions for certain classes of polyhedral spaces. A compact irreducible polyhedral  curve has tropical algebraic dimension one, while the tropicalization of an irreducible projective variety of dimension $n$ has tropical algebraic dimension~$n$. For any $n \geq 2$ and $0 \leq k \leq n$, we show the existence of a compact irreducible smooth tropical variety of dimension~$n$ with tropical algebraic dimension~$k$. In fact, such examples are given by real tori with integral structures. A key ingredient of the proof is universal tropical abelian varieties under real tori with integral structures, 
which are also of independent interest. 
\end{abstract}

\maketitle

\tableofcontents

\section{Introduction}
The \emph{algebraic dimension} $a(Z)$ of a compact connected complex manifold $Z$ is by definition the transcendence degree over the complex number field $\CC$ of its field of meromorphic functions. If $Z$ is algebraic, then $a(Z)$ is equal to the complex dimension $\dim Z$. 
In particular, if $\dim Z = 1$, then $a(Z) = 1$, because every compact Riemann surface is algebraic. 
If $\dim Z \geq 2$, then in general  $a(Z)$ can be any integer between $0$ and $\dim Z$. Further, a compact connected complex manifold $Z$ with $a(Z) = \dim Z$ ({\it i.e.}, a Moishezon manifold) need not be algebraic; see, {\it e.g.}, Hironaka's example in \cite[Appendix~B, Example~3.4.2]{Ha}. However, for a complex torus $Z$, there is a unique maximal quotient abelian variety~$A$, and $a(Z)$ is equal to $\dim A$. It follows that every complex torus $Z$ with $a(Z) = \dim Z$ is an abelian variety and thus, in particular, algebraic. 

In this paper,  translating algebraic independence into tropical language, 
we introduce the notion of tropical algebraic dimension in tropical geometry and 
show that all of the above parallelisms hold, except for the existence of a tropical version of a  Moishezon manifold. 

\subsection{Main results}
Let $X$ be an irreducible polyhedral space (see Section~\ref{sec:RPS} for details on polyhedral spaces and related notions). 
We say that $\RR$-valued functions $f_1, \ldots, f_N$ are \emph{tropically algebraically dependent} if there exist an integer $K \geq 2$, $u_1, \ldots, u_K \in \ZZ^N$, and $v_1, \ldots, v_K \in \RR$ such that 
$u_1 , \ldots , u_K$ are pairwise distinct and such that
if we write $u_k = (u_{k1}, \ldots, u_{kN})$ with $u_{kn}\in \ZZ$, then 
\[
\min_{1 \leq k \leq K} \left( 
u_{k1} f_1(x) + \cdots + u_{kN} f_N(x) + v_k
\right)
\]
occurs at least twice at every point $x \in X$. Here by adding $u \mathbf{1} = (u, \ldots, u)$ to each $u_i$ for a sufficiently large positive integer $u$, we may assume that $u_{kn}  \in \ZZ_{\geq 0}$ for all $k$ and $n$ in the above definition of tropically algebraic dependence.  We say that $f_1, \ldots, f_N$ are \emph{tropically algebraically independent} if they are not tropically algebraically dependent.

Intuitively, let $Z$ be a variety over an algebraically closed field $\KK$ with a nontrivial nonarchimedean valuation $|\ndot|$ and let $F_1, \ldots, F_N$ be nonzero rational functions on $Z$. Suppose that $F_1, \ldots, F_N$ are algebraically dependent, so 
there exist $K \geq 2$, $u_k = (u_{k1}, \ldots, u_{kN}) \in \ZZ_{\geq 0}^N$, and nonzero constants $c_k \in \KK$ for $k \in \{ 1 , \ldots , K \}$ such that 
$u_1 , \ldots , u_K$ are pairwise distinct and such that
$\sum_{k=1}^K c_k F_1^{u_{k1}} \cdots F_N^{u_{kN}} = 0$. Then for any point $x$ in the Berkovich analytification $Z^{\an}$ of~$Z$, 
\[
\min_{1 \leq k \leq K}  -\log \left| \left( c_k F_1^{u_{k1}} \cdots F_N^{u_{kN}} \right) (x) \right| 
\]
must occur at least twice. It follows that $\min_{1 \leq k \leq K} \left(
u_{k1} f_1 + \cdots + u_{kN} f_N + v_k \right)$, where 
$f_n = - \log |F_n|$
and $v_k = - \log |c_k|$, occurs at least twice at every birational point of $Z^{\an}$. This consideration motivates the definitions of tropically algebraic independence 
as described above. Indeed, our definition of 
tropical algebraic independence 
is inspired  by Jensen--Payne's  definition of tropical (linear) independence \cite{JP14, JP16}, which translates linear independence into tropical language. 

For an irreducible polyhedral space $X$, we define a tropical subsemifield $\mathcal{M}^{\mathsf{e}}(X)$ of the tropical function semifield $\mathcal{M}(X)$ whose element $f$ satisfies the following condition: the principal divisor $\zero(f)$ is written as the difference of two effective Cartier divisors. The definition of $\mathcal{M}^{\mathsf{e}}(X)$ is inspired by the fact that on a 
connected complex manifold, every principal divisor is the difference of the zero divisor and the pole divisor, which are both effective Cartier divisors. Because the same does not hold on a polyhedral space in general, we impose the above condition into $\mathcal{M}^{\mathsf{e}} (X)$.
For the further importance to consider $\mathcal{M}^{\mathsf{e}}(X)$, see Section~\ref{subsection:ag}
and 
Proposition~\ref{prop:bump}. 

We will define the tropical transcendence degree $\mathrm{t.d} (\mathcal{M}^{\mathsf{e}} (X))$ to be the supremum of the numbers of elements of $\mathcal{M}^{\mathsf{e}} (X)^{\times} = \mathcal{M}^{\mathsf{e}}(X) \setminus \{ + \infty \}$ that are tropically algebraically independent. 

Let $X$ be 
an irreducible polyhedral space. Assume that it is a smooth tropical variety or a closed polyhedral subspace of a tropical projective space. 
In this paper, we define the \emph{tropical algebraic dimension} $a^{\rm trop}(X)$ of $X$ to be $\mathrm{t.d} (\mathcal{M}^{\mathsf{e}} (X))$. 
We remark that the assumption made for~$X$ is motivated by the fact that for a compact irreducible complex analytic space $Z$, if $Z$ is smooth or a projective variety, then any principal divisor is the difference of two effective Cartier divisors.

In this paper, we also provide several pieces of evidence that show the appropriateness of our definition of tropical algebraic dimension.
The theorem below is a tropical version of the well-known fact that 
a compact Riemann surface is algebraic. 

\begin{Theorem}[see Theorem~\ref{thm:main:TAG}~(1)]
\label{thm:intro:prop:curve:1}
If $X$ is a compact irreducible polyhedral curve, then~$a^{\rm trop}(X) = 1$. 
\end{Theorem}

We establish a tropical version of the fact that every projective variety of dimension $n$ has algebraic dimension $n$. As a consequence, we will have the following theorem.

\begin{Theorem}[see Theorem~\ref{thm:main:TAG}~(3)]
\label{thm:intro:prop:image:Gm}
Let $Z$ be an irreducible projective variety in $\PP^M$ over an nonarchimedean valued field. Then tropicalization $\trop(Z)$ has tropical algebraic dimension 
$\dim Z$, {\it i.e.}, $a^{\rm trop}(\trop(Z)) = \dim Z$.  
\end{Theorem}

We will also compute the tropical algebraic dimensions of tropical abelian varieties. These are real tori with integral structures that admit a polarization, as we now explain. 
Let $M$ be a free abelian group of finite rank $n$. We set $N \colonequals \mathrm{Hom}(M,\ZZ)$ and $N_\RR = \mathrm{Hom}(M, \RR)$. Let $M^\prime$ be a lattice in $N_\RR$. A \emph{real torus with an integral structure} is the quotient space $X \colonequals N_\RR/M^\prime$. The integral structure is determined by $M$. This is a compact irreducible smooth tropical variety and in particular is a compact irreducible polyhedral space. A \emph{polarization} on $X$ is a symmetric positive definite  $\RR$-bilinear form $Q\colon N_\RR \times N_\RR \to \RR$ satisfying $Q(M^\prime \times N) \subseteq \ZZ$, which is a tropical version of Riemann's relation. A real torus $X$ with an integral structure that admits a polarization is called a \emph{tropical abelian variety}. 

\begin{Theorem} [see Theorem~\ref{thm:AlgDim:TAV}] \label{thm:int:AlgDim:TAV}
Let $X$ be a real torus with an integral structure. If $X$ is a tropical abelian variety, then  $a^{\trop} (X) = \dim (X)$. 
\end{Theorem}

We will also determine the tropical algebraic dimensions of real tori with integral structures that are not necessarily tropical abelian varieties.
A key to computing the tropical algebraic dimension of a real torus $X$ with an integral structure is the existence of a universal tropical abelian variety under  $X$.
This is a tropical abelian variety $\overline{X}^+$ equipped with a homomorphism $p^+\colon X \to \overline{X}^+$ of real tori with integral structures such that any homomorphism $f\colon X \to Y$, where $Y$ is a tropical abelian variety, factors uniquely through $p^+$. We will see in Proposition~\ref{prop:max:quot:univ} that there exist such an $\overline{X}^+$, which is unique up to canonical isomorphism; this existence result is also of independent interest. We call $\overline{X}^+$ the \emph{maximal quotient tropical abelian variety} of $X$.
Further, we will see in Remark~\ref{remark:maximal:quotient} that for a real torus $X$ with an integral structure, the homomorphism $X \to \overline{X}^+$ is surjective and that $X$ is a tropical abelian variety if and only if $\dim \big( \overline{X}^+ \big) = \dim (X)$. 

For a real torus $X$ with an integral structure, we will show in Theorem~\ref{thm:algdim:1} that the homomorphism $X \to \overline{X}^+$ induces an isomorphism $\mathcal{M}^{\mathsf{e}} (\overline{X}^+) \to \mathcal{M}^{\mathsf{e}} (X)$. Then Theorem~\ref{thm:int:AlgDim:TAV} will be generalized to the following theorem.

\begin{Theorem}[see Corollary~\ref{cor:thm:algdim:1}]
\label{thm:intro:trop:alg:dim:tori}
Let $X$ be a real torus with an integral structure and let $\overline{X}^+$ be the 
maximal quotient tropical abelian variety of $X$.
Then $a^{\rm trop}(X) = \dim \big( \overline{X}^+ \big)$. 
\end{Theorem}

Similarly to the case of complex tori and abelian varieties, 
we have the following.

\begin{Corollary} [see Corollary~\ref{cor:thm:algdim:1:bis}]
\label{cor:int:thm:algdim:1:bis}
Let $X$ be a real torus with an integral structure. Then $X$ is a tropical abelian variety if and only if $a^{\trop}(X) =\dim (X)$. 
\end{Corollary}

As in the case of compact connected complex manifolds, we also have the following.  

\begin{Theorem}[see Theorem~\ref{thm:main:TAG}~(1) and Section~\ref{subsec:alg:dim:real:tori}]
\label{thm:intro:n:geq:2}
Let $n \in \ZZ_{\geq 2}$. 
\begin{enumerate}
\item
For a compact irreducible smooth tropical variety $X$ of dimension $n$, we have $0 \leq a^{\trop} (X) \leq \dim (X)$.
\item
For any integer $k = 0, 1, \ldots, n$, 
there exists a compact irreducible smooth tropical variety $X$ such that $\dim(X) = n$ and $a^{\trop} (X) = k$. 
\end{enumerate}
\end{Theorem}

Theorem~\ref{thm:intro:n:geq:2}~(1) may be viewed as a tropical version of Siegel's theorem (see, {\it e.g.}, \cite[Proposition~2.1.9]{Huy}). We remark that assertion (1) holds for any compact irreducible polyhedral space $X$ with $\mathrm{t.d} (\mathcal{M}^{\mathsf{e}} (X))$ in place of $a^{\trop} (X)$ (see Proposition~\ref{prop:aX:leq:dimX}).

Examples satisfying the conclusion of Theorem~\ref{thm:intro:n:geq:2}~(2) will be constructed from real tori with integral structures. Using Theorem~\ref{thm:intro:trop:alg:dim:tori}, 
we show in Corollary~\ref{cor:additive:alg:dim} that 
for real tori $X_1$ and $X_2$ with integral structures, we have
$a^\mathrm{trop}(X_1 \times X_2) = a^\mathrm{trop}(X_1) + a^\mathrm{trop}(X_2)$. 
Combining the concrete examples in Examples~\ref{eg:lin:indep:0}, \ref{eg:lin:indep:1}, and  \ref{eg:lin:indep:2} with this equality will give rise to examples satisfying Theorem~\ref{thm:intro:n:geq:2}~(2). 

\subsection{Organization}

This paper consists of five sections and an appendix.
In Section~\ref{sec:RPS}, we recall the notion of polyhedral spaces and develop analytic geometry on them.
In Section~\ref{sec:trop:alg:dim}, we define irreducible polyhedral spaces and tropical algebraic dependence for meromorphic functions on them. Further, we define the tropical transcendence degree for a subsemifield of the meromorphic function semifield $\mathcal{M}(X)$ of an irreducible polyhedral space $X$.
In Section~\ref{section:TAD}, we define a subsemifield $\mathcal{M}^{\mathsf{e}}(X)$ of $\mathcal{M}(X)$ for an irreducible polyhedral space $X$. We discuss the tropical transcendence degree of $\mathcal{M}^{\mathsf{e}}(X)$ and prove Proposition~\ref{prop:aX:leq:dimX}, which leads to Theorem~\ref{thm:intro:n:geq:2}~(1). In addition, we prove Theorems~\ref{thm:intro:prop:curve:1} and~\ref{thm:intro:prop:image:Gm}.
In Section~\ref{sec:real:tori}, we recall some basic notions of real tori with integral structures and tropical abelian varieties and prove Theorem~\ref{thm:int:AlgDim:TAV}. We then discuss the tropical algebraic dimensions of real tori with integral structures that are not necessarily tropical abelian varieties. We construct a maximal quotient tropical abelian variety of a real torus with an integral structure and prove Theorem~\ref{thm:intro:trop:alg:dim:tori} and Corollary~\ref{cor:int:thm:algdim:1:bis}. We also prove Theorem~\ref{thm:intro:n:geq:2}~(2).
In Appendix~\ref{sec:appendix}, we remark on $\mathcal{M}^{\mathsf{e}}(X)$ and $\mathcal{M}(X)$ for an irreducible polyhedral space $X$ and explain why $\mathcal{M}^{\mathsf{e}}(X)$ is important in our discussion.

\bigskip
\noindent
{\sl AI Statement.}\quad
We used generative AI for a literature search, through which we found reference \cite{F21}. We also used it to check the spelling, grammar, and wording of our English text. The new notions, results, and proofs in this paper are all the work of the authors.

\medskip
\noindent
{\sl Acknowledgments.}\quad
SK is partially supported by KAKENHI 23K03041 and 25H00587, and KY is partially supported by KAKENHI 23K03046 and 24K00519.

\section{Analytic and meromorphic functions on polyhedral spaces}
\label{sec:RPS}

This section deals with rational polyhedral spaces (which we simply call polyhedral spaces). Many different forms of these spaces, such as tropical varieties in \cite{Mi06}, have been central to tropical geometry since its beginning. Here, our basic references are \cite{JRS18} and \cite{GS23a}. We introduce the f-locus $X_{\mathrm{f}}$ of a polyhedral space $X$ and use it to define meromorphic functions on~$X$. We also explain how an effective Cartier divisor defines a tropical line bundle with a global analytic section. 

We first fix the notation.
Let $\TT = \RR \cup \{+\infty\}$ be the tropical semifield with binary operations $\min$ for addition and $+$ for multiplication. We endow $\TT$ with the topology whose open basis consists of intervals $(a, +\infty]$ and $(b, c)$ for $a, b, c \in \RR$. 

Let $m \in \ZZ_{\geq 0}$. We call $\TT^m$, equipped with the product topology, the \emph{$m$-dimensional tropical affine space}. 
We set $[m] \colonequals \{1, \ldots, m\}$. For a subset $I \subseteq [m]$, we set 
\begin{align*}
\TT^m_I &\colonequals \{x = (x_1, \ldots, x_m) \in \TT^m \mid 
x_i = +\infty \text{ if } i \in I\},
\\
\RR^m_I &\colonequals \{x = (x_1, \ldots, x_m) \in \TT^m \mid 
x_i = +\infty \text{ if and only if } i \in I\}.
\end{align*}
We often identify $\TT^m_I$ and $\RR^m_I$ with $\TT^{m - |I|}$ and 
$\RR^{m - |I|}$, respectively, via $(x_i)_{i \in [m]} \mapsto (x_i)_{i \in [m] \setminus I}$. These identifications are homeomorphisms. We also have $\overline{\RR^m_I} = \TT^m_I$, where $\overline{\RR^m_I}$ denotes the closure of $\RR^m_I$ in $\TT^m$.

In the sequel, a lattice in an $\RR$-linear space ({\it i.e.}, an $\RR$-vector space) means a full lattice.

\subsection{Linear spaces with integral structures}
An \emph{integral structure} on a finite-dimensional $\RR$-linear space is a lattice in its dual space. An $\RR$-linear map between finite-dimensional $\RR$-linear spaces with integral structures is said to be \emph{integral} if it respects the integral structures.

Here is a typical example of a finite-dimensional $\RR$-linear space with an integral structure. Let~$M$ be a free $\ZZ$-module of finite rank. Then $M$ naturally defines an integral structure on $N_{\RR} \colonequals \mathrm{Hom}(M, \RR)$, and we always equip $N_{\RR}$ with this integral structure. If $M'$ is another free $\ZZ$-module of finite rank and $N'_{\RR} \colonequals \mathrm{Hom}(M', \RR)$, then an $\RR$-linear map $N'_{\RR} \to N_{\RR}$ is integral if and only if it is induced by a $\ZZ$-linear map $M \to M'$. Any finite-dimensional $\RR$-linear space with an integral structure and any integral $\RR$-linear map between such spaces arise in this way.

Another typical example is given by $\RR^m$. We note that $\ZZ^m \subseteq \RR^m $. Via the standard inner product on $\RR^m$, we regard $\ZZ^m$ as a lattice in the dual space of $\RR^m$. Thus $\RR^m$ has a natural integral structure. Further, an $\RR$-linear map $\RR^n \to \RR^m$ is integral if and only if it is represented by a matrix with entries in $\ZZ$ with respect to the standard bases.

A map $F \colon \RR^n \to \RR^m$ is called an \emph{integral affine map} if there exist an integral $\RR$-linear map $L \colon \RR^n \to \RR^m$ and $c \in \RR^m$ such that $F = L + c$. Note that $L$ is uniquely determined by $F$, and we call it the \emph{linear part} of $F$.

\subsection{Polyhedral spaces}
\label{subsec:polyhedral:spaces}

In this subsection, we recall the notion of polyhedral spaces. 

A \emph{rational polyhedron} in the Euclidean space $\RR^m$ is a (topological) subspace defined by a finite system of inequalities $\langle a, x\rangle \geq b$ in $\RR^m$, where $a \in \ZZ^m$ and $b \in \RR$. 

Next, we work over $\TT^m$. A \emph{rational polyhedron} $\sigma$ in $\TT^m$ is the closure of a rational polyhedron in $\RR^{m - |I|} \cong \RR^m_I \subseteq \TT^m$ for some $I \subseteq [m]$. The set $I$ is uniquely determined by $\sigma$, because $\RR^m_I \cap \RR^m_J = \emptyset$ for $I \neq J$. A \emph{rational polyhedral set} in $\TT^m$ is a subspace of $\TT^m$ given as a finite union of rational polyhedra. 
An \emph{open rational polyhedral set} in $\TT^m$ is an open subset of a rational polyhedral set in~$\TT^m$. Note that an open rational polyhedral set need not be open in $\TT^m$. 

For an open rational polyhedral set $V \subseteq \TT^m$, we have a decomposition $V = \bigsqcup_{I \subseteq [m]} (V \cap \RR^m_I)$, which we call the \emph{stratification} of $V$. For each $I \subseteq [m]$, if $V \cap \RR^m_I \neq \emptyset$, then $V \cap \RR^m_I$ is called a \emph{stratum} of $V$. An open rational polyhedral set has only finitely many strata.
We say that an open rational polyhedral set $V \subseteq \TT^m$ is \emph{boundaryless} if $V \subseteq \RR^m_I$ for some $I \subseteq [m]$. We remark that any stratum of a rational polyhedral set is a boundaryless open rational polyhedral set.

\begin{Terminology}
\label{term:rational:polyhedral:set}
To simplify the terminology, in what follows, we call a rational polyhedron simply a polyhedron, omitting ``rational.''  Similarly, we call 
a rational polyhedral set 
and an open rational polyhedral set 
simply a polyhedral set and an open polyhedral set, respectively, omitting ``rational.''  
\QEND
\end{Terminology}

Let $V \subseteq \TT^m$ and $W \subseteq \TT^n$ be open polyhedral sets. A map $f\colon V \to W$ is called a \emph{locally integral affine map} 
if $f$ is continuous and for any $p \in V$, there exists an open neighborhood $V_p$ of $p$ in $V$ with the following property: for any $I \subseteq [m]$ with $V_p \cap \RR^m_I \neq \emptyset$, there exist a subset $J \subseteq [n]$ and an integral affine map $F$ from $\RR^{m - |I|} \cong \RR^m_I$ to $\RR^{n - |J|} \cong \RR^n_J$ such that $\rest{f}{V_p \cap \RR^m_I} = \rest{F}{V_p \cap \RR^m_I}$. When $n = 1$, we call $f$ a locally integral affine \emph{function}. 

A locally integral affine map $f\colon V \to W$ is called an \emph{isomorphism} if it is bijective and its inverse is a locally integral affine map.
It follows from the definition that any locally integral affine map~$V \to W$ respects the stratifications of $V$ and $W$.

We introduce the notion of polyhedral spaces; see \cite{Mi06, JRS18, GS23a} for details. 
A \emph{polyhedral atlas} on a topological space $X$ is a collection of maps $\{ \alpha_i\colon V_i \to X \}_{i \in \mathcal{I}}$, where $V_i$ is an open polyhedral set in the tropical affine space $\TT^{m_i}$ of some dimension $m_i$ and $\alpha_i$ is a homeomorphism onto its image for each $i \in \mathcal{I}$, satisfying the following conditions:
$\{ \alpha_i (V_i)\}_{i \in \mathcal{I}}$ is an open covering of $X$, and
for each pair $i, j \in \mathcal{I}$, the transition map 
\[
\phi_{ij}\colon \alpha_j^{-1}(\alpha_i(V_i)) \to \alpha_i^{-1} (\alpha_j (V_j)),
\] 
given by $\phi_{ij} (x) = \alpha_i^{-1} \circ \alpha_j (x)$ for $x \in \alpha_j^{-1}(\alpha_i(V_i))$,
is a locally integral affine map.  
Two polyhedral atlases 
on a topological space $X$ are \emph{equivalent} if their union forms a polyhedral atlas on $X$. 

\begin{Definition}[polyhedral space]
\label{def:polyhedral:space}
A \emph{polyhedral space} is a second-countable, paracompact Hausdorff topological space equipped with an equivalence class of polyhedral atlases.
\QEND
\end{Definition}

Let $X$ be a polyhedral space. By a polyhedral atlas \emph{of} $X$, we mean a member of the equivalence class of polyhedral atlases that equips $X$ with a polyhedral space structure. A \emph{chart} of $X$ is a member of some polyhedral atlas of $X$.

Here we give examples of polyhedral spaces, called tropical projective spaces, that are not open polyhedral sets.
Let $m \in \ZZ_{\geq 0}$ and set
\[
  \TT\PP^m
  \colonequals 
  \left(\TT^{m+1}\setminus\{(+ \infty, \ldots, +\infty)\}\right)/\!\sim,  
\]
where $(a_0, \ldots, a_m) \sim (b_0, \ldots, b_m)$ if $b_0 = c + a_0, \ldots, b_m = c + a_m$ for some $c \in \RR$. 
For each $i = 0, \ldots, m$, we set 
\begin{align} \label{align:TC:TPS1}
U_i = \{(x_0: \cdots: x_m) \in \TT\PP^m \mid x_i \neq +\infty\}. 
\end{align}
Then $\{U_i\}_{i = 0, \ldots, m}$ is an open covering of $\TT\PP^m$. We define a map $\alpha_i\colon \TT^m \to \TT\PP^m$ by 
\[
\alpha_i\colon (x_1 , \ldots , x_m) \mapsto (x_1 : \cdots : x_{i} : 0 : x_{i+1} :\cdots :x_m). 
\]
Then $\alpha_i$ is a homeomorphism onto $U_i$, and $\{\alpha_i\colon \TT^m \to \TT\PP^m \}_{i = 0, \ldots, m}$ forms a polyhedral atlas on~$\TT\PP^m$, making $\TT\PP^m$ a polyhedral space.
We call $\TT\PP^m$ the $m$-dimensional \emph{tropical projective space}. (We will define in Subsection~\ref{subsec:generic:points} the notion of dimension for any polyhedral space, and $m$ will be equal to the dimension of $\TT\PP^m$ as a polyhedral space.)

Further, we set 
\begin{align} \label{align:TC:TPS2}
U = \bigcap_{i=0}^m U_i = \big\{ (a_0 : \cdots : a_m) \in \TT\PP^m \;\big|\; \text{$a_i \in \RR$ for every $i = 0 , 1 , \ldots , m$} \big\}.
\end{align}
We define $u_i\colon U \to \RR$ by $u_i (a_0 : \cdots : a_m) = a_i - a_0$ for $i = 1 , \ldots , m$. Then the map 
\[
(u_1 , \ldots , u_m)\colon U \to \RR^m,  \quad p \mapsto (u_1(p) , \ldots , u_m(p))
\]
is an isomorphism. We call $U$ the \emph{principal tropical algebraic torus} of $\TT\PP^m$.

\begin{Definition}[morphism of polyhedral spaces]
\label{def:polyhedral:space:morphism}
Let $X$ and $Y$ be polyhedral spaces. A \emph{morphism} from $Y$ to $X$ 
is a map $\varphi\colon Y \to X$ such that there exist polyhedral atlases $\{ \alpha_i\colon V_i \to X\}_{i \in \mathcal{I}}$ and $\{ \beta_{j}\colon W_{j} \to Y\}_{j \in \mathcal{J}}$ of $X$ and $Y$, respectively, with the following property: for any $i \in \mathcal{I}$ and $j \in \mathcal{J}$,
the map 
\[
\psi_{ij}\colon \beta_j^{-1} \left(\varphi^{-1}(\alpha_{i}(V_{i})) \right) \to V_i,
\] 
given by $\psi_{ij} (x) = \alpha_{i}^{-1} \circ \varphi\circ\beta_j (x)$ for $x \in \beta_j^{-1} \left(\varphi^{-1}(\alpha_{i}(V_{i})) \right)$,
is a locally integral affine map. 
\QEND
\end{Definition}

The composition $\varphi \circ \psi\colon Z \to X$ of two morphisms $\varphi\colon Y \to X$ and $\psi\colon Z \to Y$ is again a morphism. An \emph{isomorphism} of polyhedral spaces is a morphism that is bijective as a map and whose inverse is also a morphism of polyhedral spaces. 

\begin{Example} \label{example:isomorphism:TT}
Let $f\colon \TT \to \TT$ be an isomorphism of polyhedral spaces. Then we see that $f(+\infty) = +\infty$, so $f$ restricts to an isomorphism $\RR \to \RR$. Since $f(+\infty) = +\infty$, this restriction is an integral affine map whose linear part has slope $1$. Thus there exists a constant $c \in \RR$ such that $f(x) = x + c$ for all $x \in \TT$. In particular, $f\colon \TT \to \TT$ is an isomorphism of $\TT$-semimodules. 
\QEND
\end{Example}

We now define the notion of polyhedral subspaces. Let $X$ be a polyhedral space. Then any open subset of $X$ has a natural structure of polyhedral space. We call such a polyhedral space an \emph{open polyhedral subspace} of $X$.

Let $Y$ be a closed subset of $X$. Suppose that there exists a polyhedral atlas $\{ \alpha_i\colon V_i \to X \}_{i \in \mathcal{I}}$ of $X$ with $V_i \subseteq \TT^{m_i}$ for some $m_i \in \ZZ_{\geq 0}$ such that for any $i \in \mathcal{I}$, the closed subset $\alpha_i^{-1} (Y)$ of $V_i$ is an open polyhedral set in $\TT^{m_i}$. Then we call $Y$ a \emph{closed polyhedral subspace} of $X$. If $Y$ is a closed polyhedral subspace of $X$, one sees that for any polyhedral atlas $\{ \alpha'_j\colon V'_j \to X \}_{j \in \mathcal{J}}$ of $X$ with $V'_j \subseteq \TT^{m_j'}$, $(\alpha'_j)^{-1} (Y) \subseteq V'_j$ is an open polyhedral set in $\TT^{m_j'}$. 

Finally, a \emph{polyhedral subspace} of a polyhedral space $X$ is a closed polyhedral subspace of some open polyhedral subspace of $X$.

\begin{Example} \label{remark:closure:PT}
With the notation in (\ref{align:TC:TPS2}), 
let $Y$ be the union of finitely many polyhedra $P_1, \ldots ,P_r$ in $U \cong \RR^m$. It is a closed polyhedral subspace of $U$ and hence is a polyhedral subspace of $\TT\PP^m$. Let $\overline{Y}$ be the closure of $Y$ in $\TT\PP^m$. Then $\overline{Y} = \bigcup_{i=1}^r \overline{P_i}$, which is a closed polyhedral subspace of $\TT\PP^m$.
\QEND
\end{Example}

\begin{Remark} \label{remark:canonical:inclusion:polyhedral:subspace}
Let $Y$ be a polyhedral subspace of a polyhedral space $X$. Then the canonical inclusion $Y \hookrightarrow X$ is a morphism of polyhedral spaces.
\QEND
\end{Remark}

\subsection{Generic points} 
\label{subsec:generic:points}

Let $X$ be a polyhedral space. A point $p \in X$ is said to be \emph{generic} if there exists a chart $\alpha\colon V \to X$ with $p \in \alpha(V)$ such that $V$ is an open subset of $\RR^m$ for some $m \in \ZZ_{\geq 0}$.
Let $X_{\mathrm{gen}}$ denote the set of generic points of $X$. 
We remark that $X_{\mathrm{gen}}$ is an open and dense subset of $X$; see, {\it e.g.}, 
\cite[\S4.B]{JRS18}

Let $p \in X_{\mathrm{gen}}$. Then there exists a chart $\alpha\colon V \to X$ with $p \in \alpha(V)$ such that $V$ is an open subset of $\RR^m$ for some $m \in \ZZ_{\geq 0}$, and this integer $m$ does not depend on the choice of such a chart. We call $m$ the \emph{dimension} of $X$ at $p$, denoted by $\dim_p(X)$.  
We also define the \emph{dimension} of $X$ as $\dim(X) \colonequals \max_{p \in X_{\mathrm{gen}}} \dim_p(X)$.

By definition, every point of $X_{\mathrm{gen}}$ has an open neighborhood that is isomorphic (as a polyhedral space) to an open subset of a Euclidean space. 
Thus for any $p \in X_{\mathrm{gen}}$, the tangent space $T_p X$ of~$X$ at $p$ is defined, and it is equipped with a natural integral structure $(T^{\ast}_p X)_{\ZZ}$, which is a lattice in the cotangent space $T^{\ast}_p X$. If an $\RR$-valued function $f$ on $X$ is locally integral affine on an open neighborhood of $p$, then the differential $(df)(p)$ of $f$ at $p$ is an element of $(T_p^{\ast} X)_{\ZZ}$. We call $(df)(p)$ the \emph{linear part} of $f$ at $p$.

\begin{Example} \label{eg:NRR:linear:part}
Let $M$ be a free $\ZZ$-module of finite rank and set $N_{\RR} \colonequals \mathrm{Hom}(M, \RR)$. 
Suppose that~$V$ is an open subset of $N_{\RR}$. For any $p \in V$, we naturally have $T_p V = T_p N_{\RR} = N_{\RR}$. Let $f$ be an integral affine function on $V$. Then we can express $f = L + c$ on $V$, where $L$ is an integral $\RR$-linear form and $c \in \RR$. Via the identification $T_p V = N_{\RR}$, we have $(df)(p) = L$, which does not depend on the choice of $p \in V$.
\QEND
\end{Example}

\subsection{f-points}
\label{subsec:f:points}

In this subsection, we define the notion of f-points of a polyhedral space, which we use to define meromorphic functions in the next subsection. 
We begin by defining f-points of an open polyhedral set.
Let $V$ be an open polyhedral set in $\TT^m$. We call a point $p \in V$ an \emph{f-point} if there exists an open neighborhood $V'$ of $p$ in $V$ such that $V'$ is a boundaryless open polyhedral set. (Here ``f'' in f-points stands for ``finite.'') We call the set of f-points of $V$ the \emph{f-locus} of $V$, denoted by $V_{\mathrm{f}}$. It follows from the definition that for any open subset $W$ of $V$, we have $W_{\mathrm{f}} \subseteq V_{\mathrm{f}}$.

Next, let $X$ be a polyhedral space and let $p \in X$. For $i = 1, 2$, let $\alpha_i\colon V_i \to X$ be a chart with $p \in \alpha_i(V_i)$. Then the transition map between the charts $\alpha_1$ and $\alpha_2$ is an isomorphism of open polyhedral sets and hence respects their stratifications. It follows that $\alpha_1^{-1}(p) \in V_1$ is an f-point of $V_1$ if and only if $\alpha_2^{-1}(p) \in V_2$ is an f-point of $V_2$. Thus the following definition makes sense.

\begin{Definition}[f-point, f-locus] \label{def:f-points}
A point $p \in X$ is an \emph{f-point} if for some (and hence any) chart $\alpha\colon V \to X$ with $p \in \alpha(V)$, $\alpha^{-1}(p) \in V$ is an f-point of $V$. We call the subset of $X$ consisting of all f-points of $X$ the \emph{f-locus} of $X$, denoted by $X_{\mathrm{f}}$. 
\QEND
\end{Definition}

\begin{Example} \label{example:TP:f-locus}
We consider the case of $X = \TT\PP^m$. Then $X_{\mathrm{f}} = U$, where $U$ 
is the principal tropical algebraic torus as in (\ref{align:TC:TPS2}). Note that $U$ is isomorphic to $\RR^m$. We note that $X_{\mathrm{gen}} = U$, hence $X_{\mathrm{gen}} = X_{\mathrm{f}} = U$. 
\QEND
\end{Example}

\begin{Example} \label{example:f-locus:2}
Let $\sigma$ be a polyhedron in $\RR^m$. Then 
$\sigma_{\mathrm{f}} = \sigma$. We note that $\sigma_{\mathrm{gen}} = \mathrm{relint}(\sigma)$, the relative interior of $\sigma$. 
\QEND
\end{Example}

\begin{Proposition} \label{prop:dense:f-locus1}
Let $X$ be a polyhedral space. Then $X_{\mathrm{gen}} \subseteq X_{\mathrm{f}}$ and $X_{\mathrm{f}}$ is a dense open subset of $X$. Further, for any open subset $U \subseteq X$, we have $U \cap X_{\mathrm{f}} = U_{\mathrm{f}}$.
\end{Proposition}

\Proof
The assertions $X_{\mathrm{gen}} \subseteq X_{\mathrm{f}}$ and 
$U \cap X_{\mathrm{f}} = U_{\mathrm{f}}$ follow from the definition of $X_{\mathrm{f}}$. Since $X_{\mathrm{gen}}$ is dense in $X$, so is $X_{\mathrm{f}}$. 
\QED

\subsection{Analytic and meromorphic functions}
In this subsection, we define the notions of analytic functions and meromorphic functions.

Let $V$ be an open polyhedral set in $\RR^m$. A \emph{tropical Laurent polynomial function} on $V$ is a continuous function $f\colon V \to \TT$ that is identically $+\infty$ or such that there exist integral affine functions $F_1 , \ldots , F_r$ on $\RR^m$ with $f = \rest{\min_{i \in [r]} F_i}{V}$.

\begin{Definition} [analytic function]
Let $X$ be a polyhedral space and let $f\colon X \to \TT$ be a function. We say that $f$ is \emph{analytic} at a point $p \in X$ if 
there exists a chart $\alpha\colon V \to X$ of $X$ with $V \subseteq \TT^m$ for some $m \in \ZZ_{\geq 0}$ and $p \in \alpha(V)$ such that the composition $f \circ \alpha$ is continuous on $V$ and for any $I \subseteq [m]$, there exists a tropical Laurent polynomial function $f_I$ on $V \cap \RR^m_I$ such that $\rest{f \circ \alpha}{V \cap \RR^m_I} = f_I$. We say that $f$ is \emph{analytic} if it is analytic at any point $p \in X$.
\QEND
\end{Definition}

Note that if $f$ is analytic at $p$, then it is analytic on some open neighborhood of $p$. For an open subset $U$ of $X$, we set 
\[
\mathcal{O}_X(U) \colonequals 
\{
f\colon U \to \TT \mid \text{$f$ is an analytic function on $U$}
\}. 
\]
Then $\mathcal{O}_X(U)$ is naturally a $\TT$-semialgebra, and the assignment  
$U \mapsto \mathcal{O}_X(U)$ is a sheaf of $\TT$-semialgebras on $X$. 


Our definition of analytic functions on a polyhedral space is motivated by the fact that tropicalizations of nonarchimedean analytic functions on an algebraic torus are analytic functions in our sense; for example, this is essentially mentioned in the last two paragraphs before Definition~3.1 in \cite{Mi18}. 

\begin{Remark}
\label{remark:analytic}
Instead of saying ``analytic,'' one may use the term ``locally concave piecewise integral affine.'' However, for the reason given in the preceding paragraph, 
and also in contrast to ``meromorphic'' (discussed below), we use the term ``analytic.''
\QEND
\end{Remark}

\begin{Definition} [meromorphic function]
A \emph{meromorphic function} on a polyhedral space $X$ is a function $f\colon X_{\mathrm{f}} \to \TT$ such that for any $p \in X$, there exist an open neighborhood $U_p$ of $p$ in $X$ and functions $g, h \in \mathcal{O}_X(U_p)$ 
such that $h (U_p \cap X_{\mathrm{f}}) \subseteq \RR$ and such that $\rest{f}{U_p \cap X_{\mathrm{f}}} = \rest{g}{U_p \cap X_{\mathrm{f}}} - \rest{h}{U_p \cap X_{\mathrm{f}}}$. 
\QEND
\end{Definition}

For an open subset $U$ of a polyhedral space $X$, we set 
\[
\mathcal{M}(U)
\colonequals \{
f\colon U_{\mathrm{f}} \to \TT \mid \text{$f$ is a meromorphic function on $U$}
\}.
\]
Then $\mathcal{M}(U)$ is naturally a $\TT$-semialgebra with $\min$ for addition and $+$ for multiplication, and the assignment  
$U \mapsto \mathcal{M}(U)$ is a sheaf of $\TT$-semialgebras on $X$. 

Let $U$ be an open subset of a polyhedral space $X$. Then we have a natural map $\OO_X(U) \to \mathcal{M}(U)$ given by $f \mapsto \rest{f}{U \cap X_{\mathrm{f}}}$. This map is a homomorphism of $\TT$-semialgebras. Since any $f \in \OO_{X}(U)$ is a continuous $\TT$-valued function on $U$ and since $U \cap X_{\mathrm{f}} = U_{\mathrm{f}}$ is dense in $U$, this map is injective. Thus we usually regard $\OO_X(U) \subseteq \mathcal{M}(U)$.

For a subsemiring $\mathcal{S}$ of $\mathcal{M}(U)$, set 
\[
\mathcal{S}^{\times} \colonequals \{ f \in \mathcal{S} \mid \text{there exists $g \in \mathcal{S}$ such that $f + g = 0$} \},
\]
{\it i.e.}, $\mathcal{S}^{\times}$ is the group of invertible elements of $\mathcal{S}$.
For example, $\TT^{\times} = \RR$. Further, we have natural inclusions
\begin{align} \label{align:inclusions:functions}
\RR \subseteq \{ \text{$\RR$-valued locally integral affine functions on $U$}\} \subseteq \OO_X(U)^{\times} \subseteq \mathcal{M}(U)^{\times}.
\end{align}

\begin{Lemma} \label{lemma:invertible:meromorphic}
Let $X$ be a polyhedral space and $f \in  \mathcal{M}(X)$. 
Then $f \in \mathcal{M}(X)^{\times}$ if and only if $f$ is an $\RR$-valued function on $X_{\mathrm{f}}$.
\end{Lemma}

\Proof
The ``only if'' part is obvious from the definition. To show the other direction, suppose that $f$ is $\RR$-valued. 
Let $p \in X$. Since $f \in  \mathcal{M}(X)$, there exist an open neighborhood $U$ of $p$ in $X$ and functions $g ,h \in \mathcal{O}_X(U)$ such that $h (U \cap X_{\mathrm{f}}) \subseteq \RR$ and $\rest{f}{U \cap X_{\mathrm{f}}} = \rest{g}{U \cap X_{\mathrm{f}}} - \rest{h}{U \cap X_{\mathrm{f}}}$. Since $\rest{f}{U \cap X_{\mathrm{f}}}$ and $\rest{h}{U \cap X_{\mathrm{f}}}$ are $\RR$-valued, so is $\rest{g}{U \cap X_{\mathrm{f}}}$. It follows that $-f$ is a meromorphic function on $X$. This completes the proof.
\QED

\subsection{Cartier divisors and line bundles}

In this subsection, we discuss Cartier divisors on a polyhedral space. 
We see that effective Cartier divisors give rise to tropical line bundles equipped with global analytic sections, and vice versa.

Let $X$ be a polyhedral space. 
A \emph{Cartier datum} on $X$ is a collection of pairs $\{(U_i, f_i)\}_{i \in \mathcal{I}}$ consisting of an open subset $U_i$ of $X$ and an invertible meromorphic function $f_i \in \mathcal{M}(U_i)^{\times}$ on $U_i$
such that $X = \bigcup_{i \in \mathcal{I}} U_i$ and such that for any $i, j \in \mathcal{I}$, there exists an $\RR$-valued locally integral affine function $g_{ij}$ on $U_i \cap U_j$ satisfying
\[
\rest{f_i}{U_i \cap U_j \cap X_{\mathrm{f}}} - \rest{f_j}{U_i \cap U_j \cap X_{\mathrm{f}}} = \rest{g_{ij}}{U_i \cap U_j \cap X_{\mathrm{f}}}.
\] 
Two Cartier data $\{(U_i, f_i)\}_{i \in \mathcal{I}}$ and $\{(U_{j}^\prime, f_j^\prime)\}_{j \in \mathcal{J}}$ on $X$ are said to be \emph{equivalent} if their union forms a Cartier datum on $X$. 

A \emph{Cartier divisor} on $X$ is an equivalence class of Cartier data. By a Cartier divisor $\{(U_i, f_i)\}_{i \in \mathcal{I}}$, we mean the Cartier divisor represented by the Cartier datum $\{(U_i, f_i)\}_{i \in \mathcal{I}}$.
If $D$ and $E$ are Cartier divisors on $X$, then taking a common refinement of open coverings, we can write $D = \{(U_i, f_i)\}_{i \in \mathcal{I}}$ and $E = \{(U_i, g_i)\}_{i \in \mathcal{I}}$ over the same open covering $\{ U_i \}_{i \in \mathcal{I}}$, and we define the sum $D + E$ to be the Cartier divisor $\{(U_i, f_i + g_i)\}_{i \in \mathcal{I}}$. 

A Cartier divisor $D$ is said to be \emph{effective} if there exists a representative $\{(U_i, f_i)\}_{i \in \mathcal{I}}$ of $D$ such that $f_i \in \mathcal{O}_X(U_i) \cap \mathcal{M}(U_i)^{\times}$ for each $i \in \mathcal{I}$.

\begin{Definition}[principal divisor, linear equivalence]
Let $f \in \mathcal{M}(X)^{\times}$. Then $\{(X, f)\}$ is a Cartier datum. The Cartier divisor defined by $\{(X, f)\}$ is called the \emph{principal divisor} associated to $f$ and is denoted by $\zero(f)$. A \emph{principal divisor} is the principal divisor associated to some element of $\mathcal{M}(X)^{\times}$. For Cartier divisors $D$ and $E$ on $X$, we say that $D$ is \emph{linearly equivalent} to $E$ if $D - E$ is a principal divisor on $X$; indeed, this is an equivalence relation.
\QEND
\end{Definition}

\begin{Example} \label{example:Cartier:tropical:projective}
We consider the case of a tropical projective space $X = \TT\PP^m$. Recall from (\ref{align:TC:TPS1}), (\ref{align:TC:TPS2}), and Example~\ref{example:TP:f-locus} that for each $i = 0 , 1 , \ldots , m$, we have an open subset $U_i \subseteq X$ with $U_i \cong \TT^m$, and $X_{\mathrm{f}} = U = \bigcap_{i=0}^m U_i$. Further, we have functions $u_i\colon X_{\mathrm{f}} \to \RR$ given by $u_i(a_0 : \cdots : a_m) = a_i - a_0$ for all $i = 0, \ldots , m$ and an isomorphism $(u_1 , \ldots , u_m)\colon X_{\mathrm{f}} \to \RR^m$. 
Then for each $i, j = 0 , \ldots , m$, we have $u_j - u_i \in \OO_X(U_i)$ and $\rest{(u_j - u_i)}{U_i \cap U_j} \in \OO_X(U_i \cap U_j)^{\times}$.
It follows that for each $j = 0, \ldots , m$, the family $\{ (U_i , u_j - u_i) \}_{i \in \{ 0, 1, \ldots , m \}}$ is a Cartier datum on $\TT\PP^m$, which defines an effective Cartier divisor on $\TT\PP^m$. We call this Cartier divisor the $j$th \emph{infinite tropical hyperplane}, denoted by $H_j$. One easily checks that $\zero(u_j - u_i) = H_j - H_i$ for any $i, j \in \{ 0, 1, \ldots , m\}$. In particular, $H_i$ and~$H_j$ are linearly equivalent to each other for any $i, j \in \{0, 1, \ldots, m\}$.
\QEND
\end{Example}

Next, we define the notion of tropical line bundles on a polyhedral space. Let $X$ be a polyhedral space. A polyhedral space \emph{over} $X$ is a polyhedral space $Y$ equipped with a morphism $Y \to X$. For polyhedral spaces $Y$ and $Z$ over $X$ equipped with morphisms $g\colon Y \to X$ and $h\colon Z \to X$, respectively, a morphism $f\colon Y \to Z$ \emph{over $X$} is a morphism $f\colon Y \to Z$ such that $h \circ f = g$. 

\begin{Definition}[tropical line bundle]
Let $X$ be a polyhedral space. 
A \emph{tropical line bundle} on~$X$ is a polyhedral space $\pi\colon L \to X$ over $X$ such that 
there exists an open covering $\{ U_i \}_{i \in \mathcal{I}}$ of $X$ with the property that for each $i \in \mathcal{I}$, there exists an isomorphism $\beta_i\colon U_i \times \TT \to \pi^{-1}(U_i)$ over $U_i$, where $U_i \times \TT$ is regarded as a polyhedral space over $U_i$ with respect to the first projection.
\QEND
\end{Definition}

For a polyhedral space $X$, the first projection $X \times \TT \to X$ is a tropical line bundle on $X$, which is called the \emph{trivial} tropical line bundle on $X$.

For any $x \in X$, we have an isomorphism $\pi^{-1}(x) \cong \TT$ of polyhedral spaces. In view of Example~\ref{example:isomorphism:TT}, there exists a unique $\TT$-semimodule structure on $\pi^{-1}(x)$ such that any isomorphism $\pi^{-1}(x) \cong \TT$ of polyhedral spaces is an isomorphism of $\TT$-semimodules. Thus $\pi^{-1}(x)$ is naturally a $\TT$-semimodule. 

Let $\pi\colon L \to X$ be a tropical line bundle on a polyhedral space $X$ and let $U \subseteq X$ be an open subset. We call a map $s\colon U \to L$ over $U$ a \emph{section} of the tropical line bundle $L$ over $U$. 
If $L$ is a tropical line bundle on $X$, a section of $L$ over $U$ is canonically identified with a function $U \to \TT$. 
Using the $\TT$-semimodule structure on $\pi^{-1}(x)$ for each $x \in X$ induces a natural $\TT$-semimodule structure on the set of sections of $L$ over $U$.

\begin{Lemma} \label{lemma:isomorphism:line:bundle}
Let $X$ be a polyhedral space and let $\varphi\colon X \times \TT \to X \times \TT$ be an isomorphism of polyhedral spaces over $X$. Then there exists an $\RR$-valued locally integral affine function $g\colon X \to \RR$ such that $\varphi(x, t) = (x , g(x) + t)$ for all $(x , t) \in X \times \TT$.
\end{Lemma}

\Proof
Since $\varphi$ is an isomorphism, we have $\varphi(X \times \{ 0 \}) \subseteq X \times \RR$. We define $g\colon X \to \RR$ to be the composition
\[
\begin{CD}
X @>{x \mapsto (x,0)}>> X \times \RR @>{\rest{\varphi}{X \times \RR}}>> X \times \RR @>{\mathrm{pr}_2}>> \RR .
\end{CD}
\] 
Then $g$ is a morphism into $\RR$ and thus is an $\RR$-valued locally integral affine function. 
For any $x \in X$, since the restriction $\{ x \} \times \TT \to \{ x \} \times \TT$ of $\varphi$ is an isomorphism of polyhedral spaces sending $(x, 0)$ to $(x, g(x))$, it follows from Example~\ref{example:isomorphism:TT} that this restriction is of the form $t \mapsto g(x) + t$. Hence $\varphi$ coincides with the map given by $(x , t) \mapsto (x , g(x) + t)$. This completes the proof.
\QED

Let $\pi\colon L \to X$ be a tropical line bundle. 
We define the notion of analytic sections over an open subset $U \subseteq X$. Let $s\colon U \to \pi^{-1}(U)$ be a section and let $x \in U$. There exist an open neighborhood $U'$ of $x$ in $U$ and an isomorphism $\beta'\colon U' \times \TT \to \pi^{-1}(U')$ over $U'$. Let $f_s$ be the function on $U'$ given as the composition
\[
\begin{CD}
U' @>{s}>> \pi^{-1}(U') @>{(\beta')^{-1}}>> U' \times \TT @>{\mathrm{pr}_2}>> \TT,
\end{CD}
\]
where $\mathrm{pr}_2$ denotes the second projection. It follows from Lemma~\ref{lemma:isomorphism:line:bundle} and (\ref{align:inclusions:functions}) that the property that $f_s$ is analytic at $x$ does not depend on the choice of $U'$ or $\beta'$. We say that the section $s$ is \emph{analytic} at $x$ if $f_s$ is analytic at $x$. We say that $s$ is \emph{analytic} if it is analytic at every $x \in U$.

For a tropical line bundle $L$ on a polyhedral space $X$ and an open subset $U$ of $X$, let $\Gamma(U , L)$ denote the set of analytic sections of $L$ over $U$. Since the sum of two analytic functions on $U$ is again an analytic function, $\Gamma(U , L)$ is naturally an $\mathcal{O}_X(U)$-semimodule. In particular, it is a $\TT$-semimodule.
We often write $H^0(X, L)$ for $\Gamma(X, L)$.

An \emph{isomorphism} $L^{(1)} \to L^{(2)}$ of tropical line bundles on a polyhedral space $X$ is an isomorphism 
$f\colon L^{(1)} \to L^{(2)}$ of polyhedral spaces over $X$. By Lemma~\ref{lemma:isomorphism:line:bundle} and (\ref{align:inclusions:functions}), an isomorphism $f\colon L^{(1)} \to L^{(2)}$ of tropical line bundles induces an isomorphism $\Gamma(U , L^{(1)}) \to \Gamma(U , L^{(2)})$ of $\mathcal{O}_{X}(U)$-semimodules. 

We construct a tropical line bundle from a Cartier divisor.
Let $D$ be a Cartier divisor on $X$ and let $\{ (U_i , f_i) \}_{i \in \mathcal{I}}$ be a representative of $D$. On the polyhedral space $\bigsqcup_{i \in \mathcal{I}} U_i \times \TT$, we define an equivalence relation $\sim$ as follows: for $(u_i , t_i) \in U_i \times \TT$ and $(u_j , t_j) \in U_j \times \TT$ with $i, j \in \mathcal{I}$, we set $(u_i , t_i) \sim (u_j , t_j)$ if $u_i = u_j$ in $X$ and $t_i + (f_i - f_j)(u_i) = t_j$, where $f_i - f_j$ is regarded as an $\RR$-valued locally integral affine function on $U_i \cap U_j$. Then the quotient $\left(\bigsqcup_{i \in \mathcal{I}} U_i \times \TT\right) / \!\sim$ is naturally a tropical line bundle on $X$. This tropical line bundle is said to be \emph{associated} to the Cartier divisor $D$ and is denoted by $L_X(D)$.

Suppose that $D$ is effective. Then we can take a representative $\{ (U_i , f_i) \}_{i \in \mathcal{I}}$ of $D$ such that $f_i \in \mathcal{O}_{X}(U_i) \cap \mathcal{M}(U_i)^{\times}$ for each $i \in \mathcal{I}$. Let $L = L_X(D)$ be the tropical line bundle over $X$ associated to $D$. Then the map 
\[
\bigsqcup_{i \in \mathcal{I}} U_i \to \bigsqcup_{i \in \mathcal{I}} U_i \times \TT
\] 
given by $u_i \mapsto (u_i , f_i(u_i))$ for all $i \in \mathcal{I}$ descends to a section $1_{D}\colon X \to L$ of the tropical line bundle $\pi\colon L \to X$. Since each $f_i$ is analytic, it follows that $1_D$ is analytic. Since $f_i \in \mathcal{M}(U_i)^{\times}$, it is $\RR$-valued on $U_i \cap X_{\mathrm{f}}$. It follows that for any $x \in X_{\mathrm{f}}$, we have $1_D(x) \neq +\infty$ in the $\TT$-semimodule $\pi^{-1}(x) \cong \TT$.

The above construction of a tropical line bundle equipped with a global analytic section from an effective Cartier divisor 
can be reversed. Let $\pi\colon L \to X$ be a tropical line bundle on $X$ and let~$s \in H^0(X, L)$. Assume that $s$ does not take $+\infty$ at any f-point of $X$. There exist an open covering $\{ U_i \}_{i \in \mathcal{I}}$ of $X$ and a family $\{ \beta_i\colon U_i \times \TT \to \pi^{-1}(U_i) \}_{i \in \mathcal{I}}$ of isomorphisms over $U_i$.
For any~$i \in \mathcal{I}$, the composition 
\[
\begin{CD}
U_i @>{s}>> \pi^{-1}(U_i) @>{\beta_i^{-1}}>> U_i \times \TT @>{\mathrm{pr}_2}>> \TT,
\end{CD}
\]
where $\mathrm{pr}_2$ is the second projection, 
is an analytic function, which we denote by $f_i$. Since $s$ does not take $+\infty$ at any f-point of $X$, $f_i$ lies in $\mathcal{M}(U_i)^{\times}$. It follows that the family $\{ (U_i , f_i) \}_{i \in \mathcal{I}}$ is a Cartier datum and thus defines an effective Cartier divisor. This effective Cartier divisor depends only on $L$ and $s$ and not on the choices of the open covering and the family of isomorphisms. We write $\zero(s)$ for it. By the construction, there is an isomorphism $L \to L_{X}(\zero(s))$ under which $s$ corresponds to $1_{\zero(s)}$.

\begin{Remark} 
\label{remark:difference:global:sections}
Let $L$ be a tropical line bundle on a polyhedral space $X$. For $i = 1, 2$, let $s_i \in H^0(X, L)$ and assume that $s_i(x) \neq +\infty$ for any $x \in X_{\mathrm{f}}$. Then there exists an $f \in \mathcal{M}(X)^{\times}$ such that $s_1 = f + s_2$. In other words, $s_1 - s_2 \in \mathcal{M}(X)^{\times}$. \QEND
\end{Remark}

\subsection{Pullbacks by morphisms} \label{subsection:pullbacks}

In this subsection, we discuss the pullbacks of tropical line bundles and Cartier divisors by morphisms of polyhedral spaces. 

We first fix the notation. Let $\varphi\colon Y \to X$ be a map of sets, let $U \subseteq X$, and let $f$ be a $\TT$-valued function on $U$. Then we define $\varphi^{\ast}(f) \colonequals f \circ \rest{\varphi}{\varphi^{-1}(U)}$, which is a $\TT$-valued function on $\varphi^{-1}(U)$.

Let $\varphi\colon Y \to X$ be a morphism of polyhedral spaces. First, we consider the pullback of analytic functions. Let $U \subseteq X$ be an open subset and let $f \in \mathcal{O}_X(U)$. 
By the definitions of morphisms and analytic functions, we see that $\varphi^{\ast}(f) \in \mathcal{O}_Y(\varphi^{-1}(U))$, which defines a homomorphism $\varphi^{\ast}\colon \mathcal{O}_X(U) \to \mathcal{O}_Y(\varphi^{-1}(U))$ of $\TT$-semialgebras.
We note that if $f$ is a locally integral affine function on $U$, then~$\varphi^{\ast}(f)$ is a locally integral affine function on $\varphi^{-1}(U)$.

Next, it is routine to define the pullback of a tropical line bundle.
Let $L \to X$ be a tropical line bundle on $X$. Since it is in particular a fiber bundle over $X$, we can take its pullback $\varphi^{\ast}(L) \to Y$ as a fiber bundle. Since transition maps of tropical line bundles are given by locally integral affine functions, one easily checks that $\varphi^{\ast}(L)$ is in fact a tropical line bundle on $Y$. We call $\varphi^{\ast}(L)$ the pullback of $L$ by $\varphi$. 
We remark that for any $s \in H^0(X, L)$, we naturally have $\varphi^{\ast}(s) \in H^0(Y, \varphi^{\ast}(L))$.

Next, we discuss the pullback of a meromorphic function. To do that, 
assume that $\varphi(Y_{\mathrm{f}}) \subseteq X_{\mathrm{f}}$. 
Recall that $\mathcal{M}(X)$ is a set of $\TT$-valued functions on $X_{\mathrm{f}}$. Let $U \subseteq X$ be an open subset and recall that $U_{\mathrm{f}} = U \cap X_{\mathrm{f}}$. Since $\varphi(Y_{\mathrm{f}}) \subseteq X_{\mathrm{f}}$ and the pullback of an analytic function is analytic, for any $f \in \mathcal{M}(U)$, we have $\varphi^{\ast}(f) \in \mathcal{M}(\varphi^{-1}(U))$. This defines a homomorphism $\varphi^{\ast}\colon \mathcal{M}(U) \to \mathcal{M}(\varphi^{-1}(U))$ of $\TT$-semialgebras.

We keep the assumption that $\varphi(Y_{\mathrm{f}}) \subseteq X_{\mathrm{f}}$.  
Then for any Cartier datum $\{ (U_i , f_i) \}_{i \in \mathcal{I}}$ on $X$, we see that $\{ (\varphi^{-1}(U_i) , \varphi^{\ast}(f_i)) \}_{i \in \mathcal{I}}$ is a Cartier datum on $Y$. We call this the pullback of the Cartier datum $\{ (U_i , f_i) \}_{i \in \mathcal{I}}$. The pullback of Cartier data respects the equivalence relation on Cartier data. It follows that if $D$ is a Cartier divisor on $X$,
then the pullback $\varphi^{\ast}(D)$ as a Cartier divisor on $Y$ is well-defined. This induces a group homomorphism from the group of Cartier divisors on $X$ to the group of Cartier divisors on $Y$. Since the pullback of an analytic function is analytic, the pullback of an effective Cartier divisor is again effective.

Let $\varphi\colon Y \to X$ be a morphism of polyhedral spaces and assume that $\varphi(Y_{\mathrm{f}}) \subseteq X_{\mathrm{f}}$. Then for any Cartier divisor $D$ on $X$, it is straightforward to see that $\varphi^{\ast}(L_X(D)) \cong L_Y(\varphi^{\ast}(D))$ as tropical line bundles on $Y$.

\begin{Remark} \label{remark:pullback:compatible1}
Let $\varphi\colon Y \to X$ be as above.
Let $L \to X$ be a tropical line bundle on $X$ and let $s_1 , s_2 \in H^0(X, L)$. Assume that for $i = 1, 2$, $s_i$ does not take $+\infty$ at any f-point of $X$. Then we have $\varphi^{\ast}(s_1) , \varphi^{\ast}(s_2) \in H^0(Y , \varphi^{\ast}(L))$, and neither of them takes $+\infty$ at any f-point of $Y$. We note that if we set $f \colonequals s_1 - s_2 \in \mathcal{M}(X)^{\times}$ (cf.\ Remark~\ref{remark:difference:global:sections}), we have $\varphi^{\ast}(f) = \varphi^{\ast}(s_1) - \varphi^{\ast}(s_2)$. 
\QEND
\end{Remark}

\section{Tropical algebraic independence and tropical transcendence degree}
\label{sec:trop:alg:dim}

In this section, we first define the notion of an irreducible polyhedral space $X$. We then introduce a tropical analogue of algebraic dependence for meromorphic functions. Further, we define the tropical transcendence degree of a subsemifield of $\mathcal{M}(X)$.

\subsection{Meromorphic function semifields for irreducible polyhedral spaces}

We begin by defining irreducibility for polyhedral spaces.

\begin{Definition}[irreducible polyhedral space] \label{def:irreducible:polyhedral}
We say that a polyhedral space $X$ is \emph{reducible} if its f-locus $X_{\mathrm{f}}$ is disconnected and \emph{irreducible} if $X_{\mathrm{f}}$ is connected. 
\QEND
\end{Definition}

We remark that a connected polyhedral space may be reducible. Indeed, $\TT\PP^2 \setminus U$, where $U$ is the principal tropical algebraic torus of $\TT\PP^2$, is connected and reducible.

\begin{Lemma} \label{lemma:function:semifiels}
Let $X$ be an irreducible polyhedral space and let $f$ be a meromorphic function on $X$ such that $f \not\equiv +\infty$. Then $f$ is an $\RR$-valued function on $X_{\mathrm{f}}$.
\end{Lemma}

\Proof
We set $X_{\mathrm{f}}' \colonequals \{ p \in X_{\mathrm{f}} \mid f(p) \neq +\infty \}$ and $X_{\mathrm{f}}'' \colonequals \{ p \in X_{\mathrm{f}} \mid f(p) = +\infty \}$. Then $X_{\mathrm{f}}'$ is an open subset of $X_{\mathrm{f}}$, $X_{\mathrm{f}}''$ is a closed subset of $X_{\mathrm{f}}$, and their union equals $X_{\mathrm{f}}$. 

It suffices to show that $X_{\mathrm{f}}'' = \emptyset$. To prove this by contradiction, assume that $X_{\mathrm{f}}'' \neq \emptyset$. By our assumption that $f \not\equiv +\infty$, we also have $X_{\mathrm{f}}' \neq \emptyset$. Since $X_{\mathrm{f}}$ is connected, there exists a point $q \in \overline{X_{\mathrm{f}}'} \cap X_{\mathrm{f}}''$, where $\overline{X_{\mathrm{f}}'}$ denotes the closure of $X_{\mathrm{f}}'$ in $X_{\mathrm{f}}$. Since $q \in X_{\mathrm{f}}$ and $f(q) = +\infty$, the function~$f$ is identically $+\infty$ on some open neighborhood of $q$ in $X_{\mathrm{f}}$, which contradicts $q \in \overline{X_{\mathrm{f}}'}$.
\QED

Assume that a polyhedral space $X$ is irreducible. Let $f \in \mathcal{M}(X)$ and suppose that $f \not\equiv +\infty$. By Lemma~\ref{lemma:function:semifiels}, $f$ is an $\RR$-valued function on $X_{\mathrm{f}}$. By Lemma~\ref{lemma:invertible:meromorphic}, we have $f \in \mathcal{M}(X)^{\times}$. This shows that $\mathcal{M}(X)^{\times} = \mathcal{M}(X) \setminus \{+\infty\}$ 
and that $\mathcal{M}(X)$ is a semifield. 

\begin{Definition}[meromorphic function semifield of an irreducible polyhedral space]
Let $X$ be an irreducible polyhedral space.
We call $\mathcal{M}(X)$ the \emph{meromorphic function semifield} of $X$.
\QEND
\end{Definition}
 
\subsection{Tropical algebraic independence}
Let $X$ be an irreducible polyhedral space and let $\mathcal{M}(X)$ be the meromorphic function semifield of $X$. 
We now recall the notion of tropical algebraic independence from the introduction. 

\begin{Definition}[tropical algebraic dependence, tropical algebraic independence]
\label{def:trop:alg:indep}
Let $f_1, \ldots, f_N \in \mathcal{M}(X)^{\times}$, so the $f_n$'s are $\RR$-valued on $X_{\mathrm{f}}$. 
We say that $f_1, \ldots, f_N$ are \emph{algebraically dependent} if there exist an integer $K \geq 2$, $u_1, \ldots, u_K \in \ZZ^N$, and $v_1, \ldots, v_K \in \RR$ such that 
$u_k \neq u_{k^\prime}$ for any distinct $k, k' \in \{ 1, \ldots, K \}$ 
and such that
if we write $u_k = (u_{k1}, \ldots, u_{kN})$ with $u_{kn} \in \ZZ$, then 
\[
\min_{1 \leq k \leq K} (
u_{k1} f_1(x) + \cdots + u_{kN} f_N(x) + v_k )
\]
occurs at least twice at every point $x \in X_{\mathrm{f}}$.
We say that $f_1, \ldots, f_N$ are \emph{algebraically independent} if they are not algebraically dependent.
\QEND
\end{Definition}

The notion of algebraic independence defined above is inspired by 
that of tropical (linear) independence introduced by Jensen and Payne \cite{JP14, JP16}. 
Let $Z$ be a variety over an algebraically closed field $\KK$ with a nontrivial nonarchimedean valuation $|\ndot|$ and let $F_1, \ldots, F_N$ be rational functions on $Z$. If $F_1, \ldots, F_N$ are \emph{linearly dependent}, then there exist constants $c_1, \ldots, c_N \in \KK$ with 
$(c_1, \ldots, c_N) \neq 0$ such that 
$c_1 F_1 + \cdots + c_N F_N = 0$. Then for any birational point $x$ in the Berkovich analytification $Z^{\an}$ of $Z$, 
$
\min_{1 \leq n \leq N} (-\log |c_n F_n(x)|)
$
must occur at least twice. It follows that 
\[
\min \{f_1(x) + b_1, \ldots, f_N(x) + b_N\}, 
\]
where $f_n = -\log |F_n|$ and $b_n = -\log |c_n|$, 
occurs at least twice at every birational point of $Z^{\an}$. (See Section~\ref{subsection:tropicalization:analytic:space} for the Berkovich analytification.)
This consideration leads to the notion of tropical (linear) independence. The notion of algebraic independence for meromorphic functions runs parallel to it. 

We give a characterization of algebraic dependence. 

\begin{Proposition}
\label{prop:rephrase}
Let $X$ be an irreducible polyhedral space. Then for any $f_1, \ldots, f_N \in \mathcal{M}(X)^{\times}$, the following conditions are equivalent\textup{:}
\begin{enumerate}
\item[(i)]
$f_1, \ldots, f_N$ are algebraically dependent\textup{;}
\item[(ii)]
there exist finitely many subsets $X_1, \ldots, X_I$ of $X_{\mathrm{f}}$ with $X_{\mathrm{f}} = \bigcup_{i=1}^I X_i$ such that for each $i = 1, \ldots, I$, there exist $c^{(i)} = (c_1^{(i)}, \ldots, c_N^{(i)}) \in \ZZ^N \setminus \{ (0, \ldots, 0) \}$ and $d^{(i)} \in \RR$ satisfying
\[
c_1^{(i)} \rest{f_1}{X_i} + \cdots + c_N^{(i)} \rest{f_N}{X_i} + d^{(i)} = 0
\]
on $X_i$. 
\end{enumerate}
\end{Proposition}

\Proof
We first prove the ``(i) $\Longrightarrow$ (ii)'' direction. 
Assume that $f_1, \ldots, f_N$ are algebraically dependent. 
With the notation in Definition~\ref{def:trop:alg:indep}, 
for $1 \leq k \neq k^\prime \leq K$, we set 
\[
X_{k k^\prime} \colonequals 
\{x \in X_{\mathrm{f}} \mid 
u_{k1} f_1(x) + \cdots + u_{kN} f_N(x) + v_k
= u_{k^\prime 1} f_1(x) + \cdots + u_{k^\prime N} f_N(x) + v_{k^\prime}
\}.
\]
Then we have $X_{\mathrm{f}} = \bigcup_{1 \leq k \neq k^\prime \leq K} X_{k k^\prime}$. 
Note that if $X_{k k^\prime} \neq \emptyset$, then 
\[
(u_{k1} - u_{k^\prime 1}) \rest{f_1}{X_{k k^\prime}} + \cdots + (u_{kN} - u_{k^\prime N}) \rest{f_N}{X_{k k^\prime}} + (v_{k} - v_{k^\prime}) = 0
\]
on $X_{k k^\prime}$, and $(u_{k1} - u_{k^\prime 1}, \ldots, u_{kN} - u_{k^\prime N}) \in \ZZ^N \setminus \{ (0, \ldots, 0)\}$. Thus we obtain (ii). 

We next prove the ``(ii) $\Longrightarrow$ (i)'' direction. Assume that (ii) holds and set 
$\varphi_i \colonequals c_1^{(i)} f_1 + \cdots + c_N^{(i)} f_N + d^{(i)} \in \mathcal{M}(X)^{\times}$ for $1 \leq i \leq I$, where we recall that $\mathcal{M}(X)^{\times}$ is an abelian group. For each $\varepsilon = (\varepsilon_1, \ldots, \varepsilon_I) \in \{0, 1\}^I$, 
we set $\varphi^{(\varepsilon)} \colonequals \varepsilon_1 \varphi_1 + \cdots + \varepsilon_I \varphi_I$. 
We also set 
$u_{n}^{(\varepsilon)} \colonequals \sum_{i=1}^I \varepsilon_i c_n^{(i)} \in \ZZ$ for $1 \leq n \leq N$ and $v^{(\varepsilon)} \colonequals \sum_{i=1}^I \varepsilon_i d^{(i)} \in \RR$. 
Then 
\[
\varphi^{(\varepsilon)}
= u_{1}^{(\varepsilon)} f_1 + \cdots + u_{N}^{(\varepsilon)} f_N + v^{(\varepsilon)}. 
\]
We write $u^{(\varepsilon)} \colonequals (u_{1}^{(\varepsilon)}, \ldots, u_{N}^{(\varepsilon)}) \in \ZZ^N$. 
Set $U \colonequals \{ u^{(\varepsilon)} \mid \varepsilon \in \{0, 1\}^I \}$. For each $u \in U$, choose~$\varepsilon \in \{0, 1\}^I$ with $u^{(\varepsilon)} = u$ that minimizes $v^{(\varepsilon)}$, and let $E \subseteq \{0, 1\}^I$ be the set of these chosen elements. Then $u^{(\varepsilon)} \neq u^{(\varepsilon^\prime)}$ for any distinct 
$\varepsilon, \varepsilon^\prime \in E$. 

We claim that 
\[
\min_{\varepsilon \in E} \Big(
u_{1}^{(\varepsilon)} f_1 + \cdots + u_{N}^{(\varepsilon)} f_N + v^{(\varepsilon)}
\Big)
\]
occurs at least twice at every point $x \in X_{\mathrm{f}}$.  
Fix any $x \in X_{\mathrm{f}}$ and choose $i \in \{1, \ldots, I\}$ such that $x \in X_i$. Take $\varepsilon = (\varepsilon_1, \ldots, \varepsilon_I) \in E$ such that 
$\varphi^{(\varepsilon)} = u_{1}^{(\varepsilon)} f_1 + \cdots + u_{N}^{(\varepsilon)} f_N + v^{(\varepsilon)}$ attains the minimum at $x$. We define
$\varepsilon^\prime = (\varepsilon^\prime_1, \ldots, \varepsilon^\prime_I) \in \{0, 1\}^I$ by 
$\varepsilon^\prime_j = \varepsilon_j$ for all $j \neq i$ and $\varepsilon^\prime_i = 1 - \varepsilon_i$. Then 
$\varphi^{(\varepsilon^\prime)} = \varphi^{(\varepsilon)} \pm \varphi_i$. Since $\varphi_i = c_1^{(i)} f_1 + \cdots + c_N^{(i)} f_N + d^{(i)}$ and 
$(c_1^{(i)}, \ldots, c_N^{(i)}) \neq (0, \ldots, 0)$ by definition, we see that 
$u^{(\varepsilon)} \neq u^{(\varepsilon^\prime)}$. Let $\varepsilon^{\prime\prime} \in E$ be the unique element such that $u^{(\varepsilon^{\prime\prime})} = u^{(\varepsilon^\prime)}$. By the construction of $E$, we have $v^{(\varepsilon^{\prime\prime})} \leq v^{(\varepsilon^\prime)}$ and hence $\varphi^{(\varepsilon^{\prime\prime})}(x) \leq \varphi^{(\varepsilon^\prime)}(x)$.
Since $\rest{\varphi_i}{X_i} = 0$, we have $\varphi_i(x) = 0$, so 
\[
\varphi^{(\varepsilon^{\prime\prime})}(x) \leq \varphi^{(\varepsilon^\prime)}(x) = \varphi^{(\varepsilon)}(x) \pm \varphi_i(x) = \varphi^{(\varepsilon)}(x).
\]
Since $\varepsilon^{\prime\prime} \in E$, the minimality of $\varepsilon$ implies that 
$\varphi^{(\varepsilon^{\prime\prime})}(x) = \varphi^{(\varepsilon)}(x)$, so 
$\varphi^{(\varepsilon^{\prime\prime})}$ also attains the minimum at $x$. 
Since $u^{(\varepsilon^{\prime\prime})} = u^{(\varepsilon^\prime)} \neq u^{(\varepsilon)}$, we have $\varepsilon^{\prime\prime} \neq \varepsilon$. This completes the proof. 
\QED

\begin{Remark} \label{remark:thm:closed}
Let $f_1 , \ldots , f_N \in \mathcal{M}(X)^{\times}$. The above proof shows that if $f_1 , \ldots , f_N$ are algebraically dependent, then we can take $X_1 , \ldots , X_I$ in (ii) to be closed polyhedral subspaces of $X_{\mathrm{f}}$.
\QEND
\end{Remark}

\begin{Corollary} \label{cor:nonconstant:independence}
Let $X$ be an irreducible polyhedral space. Then for any $f \in \mathcal{M}(X)^{\times}$, $f$ is algebraically dependent if and only if 
$f$ is a constant function. 
\end{Corollary}

\Proof
Let $f \in \mathcal{M}(X)^{\times}$. 
By Proposition~\ref{prop:rephrase}, $f$ is algebraically dependent if and only if there exist finitely many subsets $X_1, \ldots, X_I$ of $X_{\mathrm{f}}$ with $X_{\mathrm{f}} = \bigcup_{i=1}^I X_i$ such that for each $i = 1, \ldots, I$, we have
$
c^{(i)} \rest{f}{X_i} + d^{(i)} = 0
$
for some $c^{(i)} \in \ZZ \setminus \{0\}$ and $d^{(i)} \in \RR$. Since $X_{\mathrm{f}}$ is connected and $f$ is continuous, this is equivalent to $f$ being constant on~$X_{\mathrm{f}}$. 
\QED

We prove a lemma that will be convenient for checking the algebraic independence of given invertible meromorphic functions. Recall from Subsection~\ref{subsec:generic:points} that $X_{\mathrm{gen}}$ is the subspace consisting of the generic points of $X$ and that for any $p \in X_{\mathrm{gen}}$, the cotangent space $T_p^{\ast} X$ of $X$ at $p$ is well-defined and has a natural integral structure.

\begin{Lemma} \label{lemma:sufficient:alg-indep}
Let $X$ be an irreducible polyhedral space. Let $f_1 , \ldots , f_r \in \mathcal{M}(X)^{\times}$. Suppose that there exists a point $p \in X_{\mathrm{gen}}$ such that 
$f_1 , \ldots , f_r$ are locally integral affine functions on some open neighborhood of $p$ in $X_{\mathrm{gen}}$
and such that their linear parts $(d f_1)(p) , \ldots , (df_r)(p)$ are $\RR$-linearly independent in $T_p^{\ast} X$. Then $f_1 , \ldots , f_r$ are algebraically independent.
\end{Lemma}

\Proof
We prove the contrapositive. Suppose that $f_1 , \ldots , f_r$ are algebraically dependent. By assumption, there exists an open neighborhood $U$ of $p$ in $X_{\mathrm{gen}}$ on which $f_1, \ldots, f_r$ are integral affine functions. By Proposition~\ref{prop:rephrase} and Remark~\ref{remark:thm:closed}, there exist finitely many closed subsets $X_1 , \ldots , X_I$ of $X_{\mathrm{f}}$ with $X_{\mathrm{f}} = \bigcup_{i=1}^I X_i$ such that condition (ii) in Proposition~\ref{prop:rephrase} is satisfied. Then there exists $i \in \{1, \ldots, I\}$ such that $U \cap X_i$ contains a  nonempty open subset $U^\prime$. 
By condition (ii) in Proposition~\ref{prop:rephrase}, there exist $(c_1 , \ldots , c_r) \in \ZZ^r \setminus \{ (0, \ldots , 0)\}$ and $d \in \RR$ such that $c_1 f_1 + \cdots + c_r f_r + d = 0$ on $U'$. Taking the linear part at any point $q \in U'$, we obtain $c_1 (df_1)(q) + \cdots + c_r (df_r)(q) = 0$. Since~$f_1, \ldots, f_r$ are integral affine on $U$, we have $c_1 (df_1)(p) + \cdots + c_r (df_r)(p) = 0$. This implies that~$(d f_1)(p) , \ldots , (df_r)(p)$ are $\RR$-linearly dependent. This completes the proof.
\QED

\begin{Proposition}
\label{prop:aX:leq:dimX0}
Let $X$ be an irreducible polyhedral space with $\dim(X) = N$. 
Assume that $X$ is compact. 
Then any $f_1, \ldots, f_{N+1} \in \mathcal{M}(X)^{\times}$ are algebraically dependent. 
\end{Proposition}

\Proof
There exists an open covering $\{ U_i \}_{i \in \mathcal{I}}$ of $X$ with the following properties:
\begin{enumerate}
\item[(i)]
for any $i \in \mathcal{I}$, there exist an open polyhedral set $V_i \subseteq \TT^{m_i}$ 
and an isomorphism $\alpha_i\colon V_i \to U_i$;  
\item[(ii)]
for any $i \in \mathcal{I}$ and any $n = 1, \ldots, N+1$, there exist functions $F_{ni} , G_{ni} \in \mathcal{O}_X(U_i)$ that are $\RR$-valued on $U_i \cap X_{\mathrm{f}}$ and satisfy $\rest{f_{n}}{U_i \cap X_{\mathrm{f}}} = \rest{F_{ni}}{U_i \cap X_{\mathrm{f}}} - \rest{G_{ni}}{U_i \cap X_{\mathrm{f}}}$;
\item[(iii)]
for any $i \in \mathcal{I}$, let $V_i = \bigsqcup_{j=1}^{s_i} V_i^{(j)}$ be the stratification of the open polyhedral set $V_i$ in $\TT^{m_i}$ (see Subsection~\ref{subsec:polyhedral:spaces}), where each $V_{i}^{(j)}$ is a boundaryless open polyhedral set in $\RR^{m_i}_{I_j}$ for some $I_j \subseteq [m_i]$. Then for any $j \in [s_i]$ and $n \in [N+1]$, the restrictions $\rest{F_{ni} \circ \alpha_i}{V_i^{(j)}}\colon V_i^{(j)} \to \RR$ and $\rest{G_{ni} \circ \alpha_i}{V_i^{(j)}}\colon V_i^{(j)} \to \RR$ are tropical Laurent polynomial functions.
\end{enumerate}
Indeed, since we consider only finitely many functions $f_1 , \ldots , f_{N+1}$, it follows straightforwardly from the definitions of meromorphic and analytic functions that there exists an open covering $\{ U_i\}_{i \in \mathcal{I}}$ satisfying conditions (i)--(iii).

Let $i \in \mathcal{I}$ and $j \in [s_i]$. Note that $V_i^{(j)} = V_i \cap \RR^{m_i}_{I_j}$. By condition (iii), each $\rest{F_{ni} \circ \alpha_i}{V_i^{(j)}}$ and $\rest{G_{ni} \circ \alpha_i}{V_i^{(j)}}$ is a finite minimum of integral affine functions on $\RR^{m_i}_{I_j}$, so there exist finitely many subsets $B_{i}^{(j , 1)} , \ldots , B_i^{(j,t_{i,j})}$ of $V_i^{(j)}$ with $V_i^{(j)} = \bigcup_{k=1}^{t_{i,j}} B_i^{(j,k)}$ such that for any $k \in [t_{i,j}]$ and $n \in [N+1]$, the functions $F_{ni} \circ \alpha_i$ and $G_{ni} \circ \alpha_i$ are integral affine functions on $B_i^{(j,k)}$; here, an integral affine function on $B_i^{(j,k)}$ means the restriction to $B_i^{(j,k)}$ of an integral affine function $\RR^{m_i}_{I_j} \to \RR$. We may and do take each $B_i^{(j,k)}$ to be a connected boundaryless open polyhedral set in $\RR^{m_i}_{I_j}$. In particular, if $A_i^{(j,k)}$ denotes the minimal affine subspace of $\RR^{m_i}_{I_j}$ containing $B_i^{(j,k)}$, then $B_i^{(j,k)}$ is an open subset of $A_i^{(j,k)}$, so $\dim(B_i^{(j,k)}) = \dim(A_i^{(j,k)})$. 

Fix $k \in [t_{i,j}]$. By condition (ii), for each $n \in [N+1]$, the composition $f_n \circ \alpha_i$ is an integral affine function on $B_{i}^{(j,k)}$ and thus extends uniquely to an integral affine function on $A_i^{(j,k)}$. Since $f_1 \circ \alpha_i , \ldots , f_{N+1} \circ \alpha_i$ extend to integral affine functions on $A_i^{(j,k)}$ and $N + 1 > N = \dim(X) \leq \dim(A_i^{(j,k)})$, there exist $(c_1^{(ijk)}, \ldots, c_{N+1}^{(ijk)}) \in \ZZ^{N+1} \setminus \{ (0, \ldots, 0) \}$ and $d^{(ijk)} \in \RR$ such that on $B_i^{(j,k)}$, we have
\begin{align} \label{align:prop:aX:leq:dimX}
c_1^{(ijk)} f_1 \circ \alpha_i + \cdots + c_{N+1}^{(ijk)} f_{N+1} \circ \alpha_i + d^{(ijk)} = 0 .
\end{align}

Now, we vary $i, j, k$. Since $X$ is compact, there exists a finite subset $\mathcal{I}_0 \subseteq \mathcal{I}$ such that $\{ U_i \}_{i \in \mathcal{I}_0}$ is a covering of  $X$. For any $i \in \mathcal{I}_0$, $j \in [s_i]$, and $k \in [t_{i,j}]$, we set $X_{ijk} \colonequals \alpha_i \big( B_i^{(j,k)} \big) \subseteq U_i \cap X_{\mathrm{f}}$. Then $\{ X_{ijk} \}_{i \in \mathcal{I}_0, j \in [s_i] , k \in [t_{i,j}]}$ is a finite family of subsets of $X$ whose union equals $X$. Further, for any $i, j, k$, it follows from (\ref{align:prop:aX:leq:dimX}) that
\[
c_1^{(ijk)} f_1 + \cdots + c_{N+1}^{(ijk)} f_{N+1} + d^{(ijk)} = 0 
\]
holds on $X_{ijk}$. By Proposition~\ref{prop:rephrase}, we conclude that $f_1, \ldots, f_{N+1}$ are algebraically dependent. 
\QED

\subsection{Tropical transcendence degree}

Let $X$ be an irreducible polyhedral space.

\begin{Definition}[tropical transcendence degree]
Let $\mathcal{S}$ be a $\TT$-subsemiring of $\mathcal{M} (X)$. We define the tropical transcendence degree of $\mathcal{S}$ to be
\[
\mathrm{t.d} (\mathcal{S}) =
\sup
\left\{
r \in \ZZ_{\geq 0} \;\left|\; 
\begin{aligned}
& \text{there exist $r$ elements $f_1, \ldots, f_r \in \mathcal{S} \cap \mathcal{M}(X)^{\times}$}\\
& \text{that are algebraically independent}
\end{aligned}
\right.
\right\}.
\]
Note that $\mathcal{S} \cap \mathcal{M}(X)^{\times} = \mathcal{S} \setminus \{ + \infty \}$.
\QEND
\end{Definition}

The proposition below may be viewed as a tropical analogue of Siegel's theorem (see, {\it e.g.}, \cite[Proposition~2.1.9]{Huy}).

\begin{Proposition}
\label{prop:aX:leq:dimX}
Let $X$ be an irreducible polyhedral space. Assume that $X$ is compact. Then for any $\TT$-subsemifield $\mathcal{S}$ of $\mathcal{M}(X)$, we have
$\mathrm{t.d} (\mathcal{S}) \leq \dim (X)$. 
\end{Proposition}

\Proof
By the definition of $\mathrm{t.d} (\mathcal{S})$, we have $\mathrm{t.d} (\mathcal{S}) \leq \mathrm{t.d} (\mathcal{M} (X))$. Thus the inequality follows from Proposition~\ref{prop:aX:leq:dimX0}.
\QED

\begin{Remark} \label{remark:Mc1}
If $X$ is a compact irreducible polyhedral space, then it follows from Propositions~\ref{prop:aX:leq:dimX} and \ref{prop:full-M:t.d} that $\mathrm{t.d} (\mathcal{M}(X)) = \dim (X)$. 
\QEND
\end{Remark}

\section{Tropical algebraic dimensions for polyhedral spaces}
\label{section:TAD}

We would like to define the notion of tropical algebraic dimension for irreducible polyhedral spaces. 
First, we recall the classical case. Let $Z$ be an irreducible and reduced analytic space over~$\CC$. Then the algebraic dimension $a(Z)$ of $Z$ is defined to be the transcendence degree over~$\CC$ of the meromorphic function field of $Z$. If $Z$ is compact, then $a(Z) \leq \dim(Z)$, and if, in addition, $Z$ is the analytification of an algebraic variety over $\CC$, then equality holds. 

When we attempt to define a tropical analogue of the algebraic dimension for an irreducible polyhedral space $X$, the most naive candidate would be $\mathrm{t.d}(\mathcal{M}(X))$. However, this does not work well because we always have $\mathrm{t.d}(\mathcal{M}(X)) \geq \dim(X)$ by Proposition~\ref{prop:full-M:t.d} (see also Remark~\ref{remark:Mc1}). 
It follows that if we define it for an irreducible polyhedral space $X$ using the notion of algebraic independence of meromorphic functions on $X$, we need to use an appropriate subsemifield of $\mathcal{M}(X)$. 

In this section, we define a subsemifield $\mathcal{M}^{\mathsf{e}}(X)$ of $\mathcal{M}(X)$ for an irreducible polyhedral space~$X$. Further, we use it to define the tropical algebraic dimension of an irreducible polyhedral space~$X$ belonging to a suitable class.

\subsection{Subsemifield $\mathcal{M}^{\mathsf{e}} (X)$}

In this subsection, we define a $\TT$-subsemifield $\mathcal{M}^{\mathsf{e}}(X)$ of $\mathcal{M} (X)$ for an irreducible polyhedral space $X$ and study its tropical transcendence degree. 

\begin{Lemma}
Let $X$ be a polyhedral space.
For any $f \in \mathcal{M}(X)^{\times}$, the following are equivalent:
\begin{enumerate}
\item[(i)]
there exist effective Cartier divisors $D$ and $E$ such that $\zero (f) = D - E$;
\item[(ii)]
there exist a tropical line bundle $L$ and sections $s ,t \in H^0 (X,L)$ with $s (x) \neq + \infty$ and $t (x) \neq + \infty$ for any $x \in X_{\mathrm{f}}$ such that $f = s - t$; see also Remark~\ref{remark:difference:global:sections}.
\end{enumerate}
\end{Lemma}

\Proof
Suppose that (i) holds and let $D$ and $E$ be as in (i). Set $L = L_X (D)$. Since $E$ is linearly equivalent to $D$, there exist $s , t_1 \in H^0 (X,L)$ with $s (x) \neq + \infty$ and $t_1 (x) \neq + \infty$ for any $x \in X_{\mathrm{f}}$ such that $\zero (s) = D$ and $\zero (t_1) = E$. Since $\zero (f) = D - E$, there exists an $\RR$-valued locally integral affine function $g$ on $X$ such that $f+g = s - t_1$. 
Set $t \colonequals g+t_1$. Then, since $g \in \left( \OO_X (X) \right)^{\times}$, $s$ and $t$ satisfy the conditions in (ii). 

Suppose that (ii) holds. Then $\zero (f) = \zero (s) - \zero (t)$, and $\zero (s)$ and $\zero (t)$ are effective. Thus we have (i).
\QED

\begin{Definition} \label{def:Mc}
Let $X$ be an irreducible polyhedral space. 
We set
\begin{equation}
\label{eqn:Rat:c}
\mathcal{M}^{\mathsf{e}}(X)
\colonequals 
\left\{
f \in \mathcal{M}(X) \;\left|\;
\text{if $f \in \mathcal{M}(X)^{\times}$, then $f$ satisfies the equivalent conditions (i) and (ii)}
\right.
\right\}. 
\end{equation}
Here, the superscript $\mathsf{e}$ stands for 
``effective-difference.'' 
\QEND
\end{Definition}

\begin{Lemma}
Let $X$ be an irreducible polyhedral space. Then $\mathcal{M}^{\mathsf{e}}(X)$ is a $\TT$-subsemifield of $\mathcal{M}(X)$. 
\end{Lemma}

\Proof
It is obvious that $\TT \subseteq \mathcal{M}^{\mathsf{e}}(X)$ and that $\mathcal{M}^{\mathsf{e}} (X)$ is closed under multiplication in the semiring $\mathcal{M}(X)$. It is also obvious that if $f \in \mathcal{M}^{\mathsf{e}}(X)$, then $-f \in \mathcal{M}^{\mathsf{e}}(X)$.

We prove that $\mathcal{M}^{\mathsf{e}} (X)$ is closed under addition in the semiring $\mathcal{M}(X)$. Let $f,g \in \mathcal{M}^{\mathsf{e}} (X) \setminus \{ + \infty \}$. Then there exist analytic tropical line bundles $L$ and $M$ on $X$ and global analytic sections $s_1 , s_2 \in H^0 (X,L)$ and $t_1 , t_2 \in H^0 (X,M)$, none of which takes $+ \infty$ at any point of $X_{\mathrm{f}}$, such that $f = s_1 - s_2$ and $g = t_1 - t_2$. Then $s_2 + t_2$, $s_1 + t_2$, and $t_1 + s_2$ are global analytic sections of $L + M$, and none of them takes $+ \infty$ at any point of $X_{\mathrm{f}}$. Further, $f = (s_1 + t_2) - (s_2 + t_2)$ and $g = (s_2 + t_1) - (s_2 + t_2)$, so we compute
\[
\min \{ f ,g \} = \min \{ s_1 + t_2 , s_2 + t_1 \} - (s_2 + t_2),
\]
where both $\min \{ s_1 + t_2 , s_2 + t_1 \}$ and $s_2 + t_2$ are global analytic sections of $L + M$ that do not take $+ \infty$ at any point of $X_{\mathrm{f}}$. This shows that $\min \{ f,g \} \in \mathcal{M}^{\mathsf{e}} (X)$, completing the proof of the lemma.
\QED

Our definition of $\mathcal{M}^{\mathsf{e}}(X)$ is inspired by the fact that principal divisors on a compact connected complex manifold can be written as the difference of two effective Cartier divisors. This is a very important property of meromorphic functions on complex manifolds; for example, it is crucially used in proving that a Moishezon complex analytic torus is algebraic.

\begin{Example} \label{example:meromorphic:tropical:projective}
We show $\mathcal{M}^{\mathsf{e}} (\TT\PP^m) = \mathcal{M} (\TT\PP^m)$. 
To see this, we note that $u_0 , \ldots , u_m \in \mathcal{M}^{\mathsf{e}}(\TT\PP^m)$, where $u_0 , \ldots , u_m$ are as defined in Example~\ref{example:Cartier:tropical:projective}; indeed, as seen in Example~\ref{example:Cartier:tropical:projective}, for any $i \in \{ 0,1,\ldots ,m\}$, we have $\zero (u_i) = H_i - H_0$, where $H_i$ and $H_0$ are effective Cartier divisors on $\TT\PP^m$. Let $U$ be the principal tropical algebraic torus as in (\ref{align:TC:TPS2}). 
We take any $f \in \mathcal{M} (\TT\PP^m)^{\times} = \mathcal{M} (\TT\PP^m) \setminus \{+\infty\}$. Since $\TT\PP^m$ is compact, there exist finitely many connected open subsets $U_1, \ldots, U_I$ of $\TT\PP^m$ and $g_i, h_i \in \OO(U_i)$ with $h_i \neq +\infty$ for $i = 1, \ldots, I$ such that 
\[
\rest{f}{U_i \cap U} = \rest{g_i}{U_i \cap U} - \rest{h_i}{U_i \cap U} 
\]
and $\rest{g_i}{U_i \cap U}$ and $\rest{h_i}{U_i \cap U}$ are tropical Laurent polynomial functions on $U_i \cap U$. 
It follows that there exists a finite set $\Sigma$ of polyhedra in $\RR^m$ that is closed under taking faces and intersections such that $\RR^m = \bigcup_{\sigma \in \Sigma} \sigma$ and $\rest{f}{\sigma}$ is integral affine for any $\sigma \in \Sigma$.  
It is well known that there exists a refinement $\Sigma^\prime$ of $\Sigma$ such that 
$f$ is written as the difference $F_1 - F_2$ of two concave 
functions~$F_1$ and $F_2$ such that $\rest{F_i}{\sigma^\prime}$ is integral affine for any $\sigma^\prime \in \Sigma^\prime$; see, {\it e.g.}, 
\cite[Theorem~4.37]{BBS} or \cite[Corollary~4.4.12]{MRbook}. 
Further, for each $F_i$, if we take an  integral affine function $\ell_{\sigma^\prime}$ on $\RR^m$ with $\rest{F_i}{\sigma^\prime} = \rest{\ell_{\sigma^\prime}}{\sigma^\prime}$ for each full-dimensional polyhedron $\sigma^\prime$ of $\Sigma^\prime$, then 
$F_i = \min_{\sigma^\prime} \{\ell_{\sigma^\prime}\}$. Thus $F_i$ is written as a tropical Laurent polynomial in $u_1 , \ldots , u_m$. Then $f$ lies in the $\TT$-subsemifield of $\mathcal{M}(X)$ generated by $u_1 , \ldots , u_m$ over~$\TT$. Since $u_1 , \ldots , u_m \in \mathcal{M}^{\mathsf{e}}(\TT\PP^m)$, this shows that $f \in \mathcal{M}^{\mathsf{e}}(\TT\PP^m)$.
\QEND
\end{Example}

Next, we discuss the pullback of meromorphic functions whose principal divisors are differences of effective Cartier divisors. 

\begin{Proposition} \label{prop:pullback:meromorphic:mathsfc}
Let $\varphi\colon Y \to X$ be a morphism of polyhedral spaces. Assume that $X$ and $Y$ are irreducible and that $\varphi(Y_{\mathrm{f}}) \subseteq X_{\mathrm{f}}$. Then $\varphi$ induces a $\TT$-semialgebra homomorphism $\varphi^{\ast}\colon \mathcal{M}^{\mathsf{e}} (X) \to \mathcal{M}^{\mathsf{e}} (Y)$.
\end{Proposition}

\Proof
By the observation in Remark~\ref{remark:pullback:compatible1}, for any $f \in \mathcal{M}^{\mathsf{e}}(X)^{\times}$, we have $\varphi^{\ast} (f) \in \mathcal{M}^{\mathsf{e}} (Y)^{\times}$: indeed, suppose that $f \in \mathcal{M}^{\mathsf{e}} (X)^{\times}$. Then there exist a tropical line bundle $L$ on $X$ and $s_1 , s_2 \in H^0 (X,L)$ such that neither $s_1$ nor $s_2$ takes $+ \infty$ at point of $X_{\mathrm{f}}$ and such that $f = s_1 - s_2$; Remark~\ref{remark:pullback:compatible1} exactly shows that $\varphi^{\ast}(f) \in \mathcal{M}^{\mathsf{e}}(Y)^{\times}$. Thus the homomorphism $\varphi^{\ast}\colon \mathcal{M}(X) \to \mathcal{M} (Y)$ of $\TT$-semialgebras restricts to a homomorphism $\varphi^{\ast}\colon \mathcal{M}^{\mathsf{e}} (X) \to \mathcal{M}^{\mathsf{e}} (Y)$.
\QED

In the rest of this subsection, we compute $\mathrm{t.d} (\mathcal{M}^{\mathsf{e}} (X))$ for several examples of $X$.

\begin{Definition}[polyhedral curve]
\label{def:trop:curve}
A \emph{polyhedral curve} is a polyhedral space of dimension one. 
\QEND
\end{Definition}

\begin{Proposition}
\label{prop:curve:1}
Let $\Gamma$ be a compact irreducible polyhedral curve. Then 
$\mathrm{t.d} (\mathcal{M}^{\mathsf{e}} (\Gamma)) = 1$. 
\end{Proposition}

\Proof
By Proposition~\ref{prop:aX:leq:dimX}, it suffices to show that $\mathrm{t.d} (\mathcal{M}^{\mathsf{e}} (\Gamma)) \geq 1$. By Corollary~\ref{cor:nonconstant:independence}, we only need to construct a nonconstant analytic function in $\mathcal{M}^{\mathsf{e}}(\Gamma)$.

Since $\Gamma$ has a generic point, it contains an open polyhedral subspace that is isomorphic to a nonempty open interval of $\RR$. It follows that 
there exists a chart $(\alpha_0 \colon V_0 \to \Gamma)$ with $\alpha_0(V_0) \subseteq \Gamma_{\mathrm{f}}$ such that $V_0 = (- 2 \epsilon , 2 \epsilon) \subseteq \RR$ for some $\epsilon > 0$. Let $\psi_+$ and $\psi_-$ be the integral affine functions on $\RR$ given by $\psi_+ (v) = \epsilon + v$ and $\psi_- (v) = \epsilon - v$ for $v \in \RR$. Further, set
$\Psi \colonequals \min \{ \psi_+  , \psi_- \}$ and $\Psi_0 \colonequals \max \{ \Psi , 0 \}$. Then $\Psi_0$ has support $[-\epsilon , \epsilon] \subseteq V_0$. It follows that there exists a meromorphic function $f$ on $\Gamma$ such that, as a function on $\Gamma_{\mathrm{f}}$, $\alpha_0^{\ast} (f) = \Psi_0$ and $f$ is identically $0$ outside $K \colonequals \alpha_0 ([-\epsilon , \epsilon])$.

Set $U_1 \colonequals \alpha_0 ((-\epsilon/2 , \epsilon/2 ))$ and $U_2 \colonequals \Gamma \setminus \{ \alpha_0 (0) \}$. Then $\{ U_1 , U_2 \}$ is an open covering of $\Gamma$.  
Set $g_1 \colonequals \rest{f}{U_1}$ and $g_2 \colonequals \rest{-f}{U_2}$. Then $g_1$ and $g_2$ are analytic functions on $U_1$ and $U_2$ that are $\RR$-valued locally integral affine functions except at $\alpha_0(0)$ and $\{ \alpha_0 (\pm \epsilon) \}$, respectively. It follows that $\{ (U_1 , g_1) , (U_2 , 0)\}$ and $\{ (U_1 , 0) , (U_2 , g_2) \}$ are Cartier data on $\Gamma$ defining effective Cartier divisors $D$ and $E$, respectively. Further, we have $\zero (f) = D - E$.
This completes the proof.
\QED

Next, we discuss $\mathcal{M}^{\mathsf{e}} (X)$ for an irreducible closed polyhedral subspace $X$ of a tropical projective space.

\begin{Proposition} \label{prop:irreducible:closed:in:proj}
Let $X$ be an irreducible closed polyhedral subspace of $\TT\PP^m$. Then there exists a unique subset $I \subseteq [m]$ such that $X_{\mathrm{f}} = X \cap \RR^m_I$. Further, $X = \overline{X \cap \RR^m_I}$.
\end{Proposition}

\Proof
The last assertion follows from the first one and Proposition~\ref{prop:dense:f-locus1}. We now prove the first assertion. Take a subset $I \subseteq [m]$ such that $\RR^m_I$ is a maximal stratum with $X_I \colonequals X \cap \RR^m_I \neq \emptyset$. Then $X_I$ is an open subset of $X$, and $X_I \subseteq X_{\mathrm{f}}$. Note that by the definition of f-points, no point in $\overline{X_I} \setminus X_I$ can be an f-point of $X$. Thus $X_{\mathrm{f}} \subseteq X_I \cup (X \setminus \overline{X_I})$. Note that $X_I$ and $X \setminus \overline{X_I}$ are open subsets of $X$ with $X_{I} \cap (X \setminus \overline{X_I}) = \emptyset$. Since $X_{\mathrm{f}}$ is connected by the irreducibility of $X$, it follows that $X_{\mathrm{f}} \subseteq X_I$. This proves the first assertion, completing the proof.
\QED

\begin{Proposition}
\label{prop:TPn}
Let $X$ be an irreducible closed polyhedral subspace of $\TT\PP^m$. 
Then 
$\mathrm{t.d} (\mathcal{M}^{\mathsf{e}} (X)) = \dim (X)$.
\end{Proposition}

\Proof
By Proposition~\ref{prop:aX:leq:dimX}, it suffices to show that $\mathrm{t.d} (\mathcal{M}^{\mathsf{e}} (X)) \geq \dim (X)$.
By Proposition~\ref{prop:irreducible:closed:in:proj}, there exists a unique $I \subseteq [m]$ such that $X_{\mathrm{f}} = X \cap \RR^m_I$. The closure $\overline{\RR^m_I}$ of $\RR^m_I$ in $\TT\PP^m$ is isomorphic to $\TT\PP^n$, where $n = m - |I|$. Let $U \cong \RR^m$ be the f-locus of $\TT\PP^m$. Replacing $\TT\PP^m$ by $\overline{\RR^m_I} \cong \TT\PP^n$ if necessary, we may assume that $X \subseteq \TT\PP^n$ and $X_{\mathrm{f}} = X \cap U$.
Let $u_1 , \ldots , u_n$ be as in Example~\ref{example:TP:f-locus}, which form a basis of the integral structure of $U \cong \RR^n$. As mentioned in Example~\ref{example:meromorphic:tropical:projective}, we have $u_1 , \ldots, u_n \in \mathcal{M}^{\mathsf{e}} (\TT\PP^n)^{\times}$.
For $j=1 , \ldots , n$, we set $f_j \colonequals \rest{u_j}{X_{\mathrm{f}}}$ as functions. Noting Remark~\ref{remark:canonical:inclusion:polyhedral:subspace}, we see from Proposition~\ref{prop:pullback:meromorphic:mathsfc} that 
$f_1 , \ldots , f_n \in \mathcal{M}^{\mathsf{e}} (X)^{\times}$. 
Take a point $p \in X_{\mathrm{gen}} \subseteq X_{\mathrm{f}} \subseteq U$ with $\dim_p (X) = \dim (X) =:k$. Since $(du_1)(p) , \ldots , (du_n)(p)$ form an $\RR$-basis of the cotangent space $T_p^{\ast} U$, the differentials $(df_1)(p) , \ldots , (df_n)(p)$ generate $T_p^{\ast} X$ over $\RR$. It follows that there exist $j_1 < \ldots < j_k$ such that $(df_{j_1})(p) , \ldots , (df_{j_k})(p)$ form an $\RR$-basis of $T_p^{\ast} X$. By Lemma~\ref{lemma:sufficient:alg-indep}, this shows that $f_{j_1} , \ldots , f_{j_k}$ are tropically algebraically independent. Thus $\mathrm{t.d} (\mathcal{M}^{\mathsf{e}} (X)) \geq k = \dim (X)$.
\QED

\subsection{Tropicalization of irreducible closed subset of a projective space} \label{subsection:tropicalization:analytic:space}

In this subsection, we prove that the tropicalization of an irreducible closed subset of the $m$-dimensional projective space over a nonarchimedean field is an irreducible closed polyhedral subspace of $\TT\PP^m$.

We begin by recalling the analytification of an algebraic variety over a nonarchimedean field. 
Let $\KK$ be a field with a nonarchimedean absolute value $|\ndot|_{\KK}$ and assume that $\KK$ is complete with respect to $|\ndot|_{\KK}$. To an algebraic variety $X$ over $\KK$, one associates a topological space $X^{\an}$, called the \emph{analytification} of $X$, which we describe here. For a scheme point $p \in X$, let $\KK(p)$ denote the residue field of $X$ at $p$. Then 
\[
X^{\an} = \{ (p ,|\ndot|) \mid \text{$p \in X$ and $|\ndot|$ is an absolute value on $\KK (p)$ extending $|\ndot|_{\KK}$} \},
\]
which is equipped with the weakest topology such that for any Zariski open subset $U \subset X$, $U^{\an}$ is open in $X^{\an}$, and for any $f \in \OO_X(U)$, the map $(p,|\ndot|) \mapsto |f(p)|$ from $U^{\an}$ to $\RR_{\geq 0}$ is continuous, where $f(p)$ is the image of $f$ in $\KK(p)$.
One shows that if $X$ is proper over $\KK$, then $X^{\an}$ is a compact Hausdorff space. 

Let 
$\pi\colon \mathbb{A}^{m+1}_{\KK} \setminus \{ (0, \ldots , 0 ) \} \to \PP^m_{\KK}$
be the natural morphism and let $T_0 , \ldots , T_m$ be the coordinates on $\mathbb{A}^{m+1}_{\KK}$. The valuation map
\[
\left( \mathbb{A}^{m+1}_{\KK} \setminus \{ (0, \ldots , 0 ) \} \right)^{\an} \to \TT^{m+1} \setminus \{ (+ \infty , \ldots , + \infty ) \} ; \quad
(p , |\ndot|) \mapsto (- \log |T_0 (p)| , \ldots , - \log |T_m (p)|)
\]
descends to a unique continuous map
$\val\colon \left( \PP^m_{\KK} \right)^{\an} \to \TT\PP^m$,
called the \emph{valuation map} for $\left( \PP^m_{\KK} \right)^{\an}$. We call $T_0 , \ldots , T_m$ the \emph{homogeneous coordinates} on $\PP^m_{\KK}$.

\begin{Proposition} \label{prop:tropicalization}
Let $X$ be a closed subset of $\PP^m_{\KK}$. Then $\val (X^{\an})$ is a closed polyhedral subspace of $\TT\PP^m$. Further, if $X$ is irreducible, then $\val (X^{\an})$ is irreducible.
\end{Proposition}

\Proof
Let $T_0 , \ldots , T_m$ be the coordinates as above. 
For each $i \in \{ 0, 1, \ldots , m \}$, let $H_i$ be the hyperplane in $\PP^m_{\mathbb{K}}$ defined by $T_i = 0$.
For a subset $I \subseteq \{ 0 , 1, \ldots , m\}$, set $\left( \PP^m_{\KK} \right)_{I} \colonequals \bigcap_{i \in I} H_i$.
Then $\left( \PP^m_{\KK} \right)_{I}$ is naturally isomorphic to $\PP^{m-|I|}_{\KK}$. Similarly, for a subset $I \subseteq \{ 0 , 1, \ldots , m\}$, we set
\[
\TT\PP^m_I \colonequals \{ (a_0 : \cdots :a_m) \in \TT\PP^m \mid \text{$a_i = + \infty$ for all $i \in I$}\},
\]
and then $\TT\PP^m_I$ is naturally isomorphic to $\TT\PP^{m - |I|}$.
We note that the valuation map $\val\colon \left( \PP^m_{\KK} \right)^{\an} \to \TT\PP^m$ restricts to a map $\left( \PP^m_{\KK} \right)_{I}^{\an} \to \TT\PP^m_I$, which coincides with the valuation map for $\left( \PP^m_{\KK} \right)_{I}^{\an} \cong \big( \PP^{m-|I|}_{\KK}\big)^{\an}$.

Since $\val ((X_1 \cup X_2)^{\an}) = \val (X_1^{\an}) \cup \val (X_2^{\an})$ for closed subsets $X_1$ and $X_2$ of $\PP^m_{\KK}$, we may assume that $X$ is irreducible. Further, 
replacing $\PP^m_{\KK}$ by a minimal $(\PP^m_{\KK})_I$ containing $X$ if necessary, we may assume that $X$ has nonempty intersection with the principal torus $T$ of $\PP^m_{\KK}$. By \cite[Theorem~A]{BG84}, $\val \left( (X \cap T)^{\an} \right)$ is connected and a finite union of polyhedra in $(\TT\PP^m)_{\mathrm{f}} \cong \RR^m$; see also \cite[Theorem~2.2.3]{EKL06} and \cite[Theorem~3.3]{Gubler}. Since $(X \cap T)^{\an}$ is dense in $X^{\an}$, $\val \left( (X \cap T)^{\an} \right)$ is dense in $\val (X^{\an})$, and thus $\val (X^{\an}) = \overline{\val \left( (X \cap T)^{\an} \right)}$. As seen in Example~\ref{remark:closure:PT}, this is a closed polyhedral subspace of $\TT\PP^m$. Further, since $\val \left( (X \cap T)^{\an} \right)$ is the f-locus of $\val (X^{\an})$ and is connected, $\val (X^{\an})$ is irreducible.
\QED

\begin{Definition} [tropicalization] \label{def:tropicalization}
With the notation in Proposition~\ref{prop:tropicalization}, we call $\val (X^{\an})$ the \emph{tropicalization} of $X$, denoted by $\Trop(X)$.
\QEND
\end{Definition}

Let $X$ be an irreducible closed subset of $\PP^m_{\KK}$. Then by Proposition~\ref{prop:tropicalization}, the tropicalization $\Trop(X)$ of $X$ is an irreducible closed polyhedral subspace of $\TT\PP^m$. As a consequence of Proposition~\ref{prop:TPn}, we obtain the following corollary.

\begin{Corollary}
\label{cor:prop:image:Gm}
Let $X$ and $\Trop(X)$ be as above. Then
$\mathrm{t.d} (\mathcal{M}^{\mathsf{e}} (\Trop(X))) = \dim (X)$.
\end{Corollary}

\subsection{Tropical algebraic dimensions} \label{subsection:ag}

We wish to define the tropical algebraic dimension of an irreducible polyhedral space $X$ using a suitable subsemifield of $\mathcal{M}(X)$. 
In complex analytic geometry, a complex manifold has the property that any principal divisor can be written as the difference of two effective Cartier divisors. A projective variety is another example with this property. 
From this observation, we expect the subsemifield $\mathcal{M}^{\mathsf{e}} (X)$ to be a reasonable candidate; see also the beginning of this section. 

However, the above analogy does not completely ensure its validity. In the classical setting, there exists a proper algebraic surface $S$ over $\CC$ that has no nontrivial effective Cartier divisors (cf.\ \cite[Example~12.3]{F21}); on such an $S$, no nontrivial principal divisor can be written as the difference of two effective Cartier divisors. This fact indicates that for an arbitrary polyhedral space $X$, the condition imposed on $\mathcal{M}^{\mathsf{e}}(X)$ might be too strong.

In this paper, we define the tropical algebraic dimension of an irreducible polyhedral space $X$ to be $\mathrm{t.d.}(\mathcal{M}^{\mathsf{e}}(X))$, provided that $X$ is a smooth tropical variety (whose definition will be recalled below) or a closed polyhedral subspace of a tropical projective space. The above observation from the classical setting suggests that the condition imposed on $\mathcal{M}^{\mathsf{e}}(X)$ is well-motivated for such an~$X$.

Let us recall the notion of smooth tropical varieties, following \cite[Definition~8]{MZ14}, \cite[Definition~4.15]{JSS19}, and \cite[Section~2.5]{AP20+}. For a loopless matroid $M$, let $B(M)$ be its Bergman fan in a tropical projective space (see Shaw \cite[Section~2.4]{Sh13}). The support $|B(M)|$ is called a \emph{Bergman support}. A polyhedral space $X$ is called a \emph{smooth tropical variety} if every point of $X$ has an open neighborhood that is isomorphic, as a polyhedral space, to an open subset of $|B(M)|\times\mathbb{T}^m$ for some loopless matroid $M$ and some nonnegative integer $m$.

Here are examples of smooth tropical varieties.
\begin{enumerate}
\item
Let $\Gamma$ be a polyhedral curve. Suppose that each point $p \in \Gamma$ satisfies the following:
\begin{itemize}
\item
if $p$ is not an f-point, there exists a chart $\alpha\colon (a,+\infty] \to \Gamma$ with $\alpha(+ \infty) = p$;
\item
if $p$ is an f-point, $\Gamma$ is locally isomorphic at $p$ to an open neighborhood of $(0, \ldots , 0)$ in 
\[
\left\{ \sum_{i=1}^d s_i \mathsf{e}_i  - t \sum_{i=1}^d\mathsf{e}_i  \in \RR^d \mid \text{$s_1 , \ldots , s_d , t \in \RR_{\geq 0}$ and at most one of them is positive} \right\}
\]
for some positive integer $d$, where $\mathsf{e}_1, \ldots, \mathsf{e}_d$ are the standard vectors of $\RR^d$.
\end{itemize}
Then $\Gamma$ is a smooth tropical variety. A smooth tropical variety of dimension $1$ is called a \emph{smooth tropical curve}.
\item
Both $\RR$-linear spaces and real tori with integral structures (see Section~\ref{subsection:RTWIS} for the definition) are smooth tropical varieties.
\end{enumerate}

Now, we define the tropical algebraic dimension for a certain class of polyhedral spaces.

\begin{Definition}[tropical algebraic dimension]
\label{definition:TAD}
Let $X$ be an irreducible polyhedral space. Assume that $X$ is either a smooth tropical variety or a closed polyhedral subspace of $\TT\PP^m$.
Then we define 
\[
a^{\trop}(X) \colonequals \mathrm{t.d} (\mathcal{M}^{\mathsf{e}} (X))
\in \ZZ_{\geq 0} \cup\{+\infty\}, 
\] 
and call it the \emph{tropical algebraic dimension} of $X$. 
\QEND
\end{Definition}

If an irreducible polyhedral space $X$ satisfying the assumption in Definition~\ref{definition:TAD} is compact, then $a^{\trop} (X) \in \ZZ_{\geq 0}$ by Proposition~\ref{prop:aX:leq:dimX}. 

We now summarize the results on the tropical algebraic dimension that were essentially proved in the previous subsections; indeed, (1) follows from Propositions~\ref{prop:aX:leq:dimX} and \ref{prop:curve:1}, (2) is a reformulation of Proposition~\ref{prop:TPn}, and (3) is a reformulation of Corollary~\ref{cor:prop:image:Gm}.

\begin{Theorem} \label{thm:main:TAG}
Let $X$ be a compact irreducible polyhedral space. 
\begin{enumerate}
\item
If $X$ is a smooth tropical variety, then $a^{\trop} (X) \leq \dim (X)$. Further, if $\dim (X) = 1$, then $a^{\trop}(X) = 1$.
\item
If $X$ is a closed polyhedral subspace of a tropical projective space, then $a^{\trop} (X) = \dim (X)$.
\item
For an irreducible closed subset $Z$ of a projective space over a complete nonarchimedean field, we have $a^{\trop} ( \Trop(Z) ) = \dim (Z)$.
\end{enumerate}
\end{Theorem}

For an arbitrary irreducible tropical variety $X$ (not necessarily smooth), it is an interesting question as to which subsemifield of $\mathcal{M}(X)$ should be used to define the tropical algebraic dimension of~$X$.

\section{Tropical algebraic dimensions of real tori with integral structures}
\label{sec:real:tori}

In this section, we study the tropical algebraic dimensions of real tori with integral structures. We prove that the tropical algebraic dimension of a tropical abelian variety equals its dimension. Further, we discuss the tropical algebraic dimension of a real torus with an integral structure that is not necessarily a tropical abelian variety. We show that there are similarities between our tropical algebraic dimensions of real tori with integral structures and the algebraic dimensions of complex tori.

\subsection{Real tori with integral structures} 
\label{subsection:RTWIS}
Let $M$ be a free $\ZZ$-module of rank $n$, $N = \Hom(M, \ZZ)$ be the dual, and  $N_\RR = \mathrm{Hom}(M, \RR)$. A $\ZZ$-basis of $M$ defines an $\RR$-linear isomorphism $N_{\RR} \to \RR^n$.
This isomorphism gives a polyhedral atlas for $N_{\RR}$ consisting of a single chart, which defines a polyhedral space structure on $N_{\RR}$. One easily sees that this structure is independent of the choice of a $\ZZ$-basis of $M$. In the sequel, we always regard $N_{\RR}$ as a polyhedral space equipped with this structure.

Let $M' \subseteq N_{\RR}$ be a lattice (by which we mean a full lattice) and let $\pi\colon N_{\RR} \to N_{\RR} / M'$ be the quotient map. Then $X \colonequals N_{\RR} / M'$ is a real torus of dimension $n$. Since the action of $M'$ on~$N_{\RR}$ respects the integral structure and $\pi$ is a local homeomorphism, $X$ admits a unique polyhedral structure such that for any open subset $V \subseteq N_{\RR}$, if the restriction $\rest{\pi}{V}\colon V \to \pi(V)$ is a homeomorphism, then $\rest{\pi}{V} $ is an isomorphism of polyhedral spaces. Thus we naturally regard $X$ as a polyhedral space.

\begin{Definition}[real torus with an integral structure]
\label{def:real:torus}
With the notation above, we call $X = N_\RR/M^\prime$ a \emph{real torus with an integral structure}. Here, the integral structure is given by $M$. 
\QEND
\end{Definition}

\begin{Definition}[homomorphism]
\label{def:real:torus:hom}
For $i=1,2$, let $M_i$ be a free $\ZZ$-module of finite rank and set $N_{i\,\RR} = \mathrm{Hom}(M_i, \RR)$. 
Let $X_1 = N_{1\,\RR}/M_1^\prime$ and $X_2 = N_{2\,\RR}/M_2^\prime$ be real tori with integral structures. We say that a map $f\colon X_1 \to X_2$ is a \emph{homomorphism} if $f$ is both a morphism of polyhedral spaces and a group homomorphism. 
\QEND
\end{Definition}

Let $f\colon X_1 \to X_2$ be a homomorphism of real tori with integral structures. For $i = 1, 2$, the natural projection $N_{i\,\RR} \to X_i$ is a universal covering, so $f$ lifts to a unique map $\widetilde{f}\colon N_{1\,\RR} \to N_{2\,\RR}$ with $\widetilde{f}(0) = 0$. Since $f$ is a group homomorphism and locally integral affine, $\widetilde{f}$ is an $\RR$-linear map that respects the integral structures. Further, since $\widetilde{f}$ descends to $f$, we have $\widetilde{f}(M_1^\prime) \subseteq M_2^\prime$. Conversely, any $\RR$-linear map $F\colon N_{1\,\RR} \to N_{2\,\RR}$ that respects the integral structures and satisfies $F(M_1^\prime) \subseteq M_2^\prime$ descends to a homomorphism $X_1 \to X_2$ of real tori with integral structures.

\begin{Terminology}
\label{terminology:int:str}
To simplify the terminology, in what follows, we call a real torus with an integral structure simply \emph{a real torus}, omitting ``with an integral structure.'' Similarly, we call a homomorphism of real tori with integral structures simply \emph{a homomorphism of real tori}, omitting ``with integral structures.'' 
\QEND
\end{Terminology}

\subsection{Tropical line bundles on real tori}
In this subsection, we review the Appell--Humbert theory of tropical line bundles on real tori ({\it i.e.}, real tori 
with integral structures; see Terminology~\ref{terminology:int:str}). 
Let $M$ be a free $\ZZ$-module of finite rank, $N = \Hom(M, \ZZ)$, $N_{\RR} = \mathrm{Hom}(M, \RR)$, $M^\prime$ be a lattice in $N_\RR$, and $X = N_\RR/M^\prime$ be a real torus. 

Let $Q\colon N_{\RR} \times N_{\RR} \to \RR$ be a symmetric $\RR$-bilinear form with $Q(M' \times N) \subseteq \ZZ$ and let $\ell\colon N_{\RR} \to \RR$ be an $\RR$-linear map. Then for any $u' \in M'$, the assignment 
\begin{equation}
\label{eqn:action}
 u^\prime \cdot (x, t) 
  \colonequals 
  \left(x + u^\prime, \; t - Q(u^\prime, x) - \frac{1}{2} Q(u^\prime, u^\prime)
  + \ell(u^\prime)\right)
\end{equation}
defines an isomorphism $N_{\RR} \times \TT \to N_{\RR} \times \TT$ of polyhedral spaces, so it defines an action of $M'$ on $N_{\RR} \times \TT$. Further, one checks that the quotient $L(Q, \ell) \colonequals (N_\RR \times \TT)/M^\prime$ is a tropical line bundle on~$X$. 

The following theorem shows that any tropical line bundle on $X$ arises in this way. 

\begin{Theorem}[tropical Appell--Humbert Theorem {\cite[Proposition~28]{Su21}}, {\cite[Theorem~7.2]{GS23b}}]
\label{thm:trop:Appell:Humbert} 
Let $M$, $N$, and $X = N_{\RR} / M'$ be as above. Let $L$ be a tropical line bundle on $X$. Then there exist a symmetric $\RR$-bilinear form $Q\colon N_\RR \times N_\RR \to \RR$ with $Q(M' \times N) \subseteq \ZZ$ and an $\RR$-linear map $\ell\colon N_{\RR} \to \RR$ such that $L$ is isomorphic to $L(Q, \ell)$. Further, $L(Q, \ell)$ is isomorphic to $L(Q^\prime, \ell^\prime)$ if and only if $Q = Q^\prime$ and $(\ell^\prime - \ell)(N) \subseteq \ZZ$. 
\end{Theorem}

For $i=1,2$, let $M_i$ be a free $\ZZ$-module of finite rank and set $N_{i} \colonequals \mathrm{Hom}(M_i, \ZZ)$ and $N_{i\,\RR} = \mathrm{Hom}(M_i, \RR)$.  Let $X_1 = N_{1\,\RR}/M_1^\prime$ and $X_2 = N_{2\,\RR}/M_2^\prime$ be real tori 
and let $\varphi\colon X_1 \to X_2$ be a homomorphism with $\RR$-linear lift $\widetilde{\varphi}\colon N_{1\,\RR} \to N_{2\,\RR}$. Given a positive semidefinite symmetric $\RR$-bilinear form $Q_2\colon N_{2\,\RR} \times N_{2\,\RR} \to \RR$ with $Q_2(M_2^\prime \times N_2) \subseteq \ZZ$, we define
\[
\varphi^*(Q_2)\colon N_{1\,\RR} \times N_{1\,\RR} \to \RR, 
\qquad 
(x, y) \mapsto Q_2(\widetilde{\varphi}(x), \widetilde{\varphi}(y)). 
\]
Then $\varphi^*(Q_2)$ is a positive semidefinite symmetric $\RR$-bilinear form on $N_{1\,\RR}$. Further, since $\widetilde{\varphi}(N_1) \subseteq N_2$ and $\widetilde{\varphi}(M_1^\prime) \subseteq M_2^\prime$, we have $(\varphi^*(Q_2))(M_1^\prime \times N_1) \subseteq \ZZ$. Similarly, given an $\RR$-linear form $\ell_2\colon N_{2\,\RR} \to \RR$, we define $\varphi^{\ast}(\ell_2)\colon  N_{1\,\RR} \to \RR$ by the composition $\ell_2 \circ \widetilde{\varphi}$. We call $(\varphi^{\ast}(Q_2), \varphi^{\ast}(\ell_2))$ the \emph{pullback} of $(Q_2, \ell_2)$ by $\varphi$. By construction, there is a natural isomorphism $\varphi^{\ast}(L(Q_2, \ell_2)) \cong L(\varphi^{\ast}(Q_2), \varphi^{\ast}(\ell_2))$.

Let $(Q, \ell)$ be a pair of a symmetric $\RR$-bilinear form $Q\colon N_{\RR} \times N_{\RR} \to \RR$ with $Q(M' \times N) \subseteq \ZZ$ and an $\RR$-linear map $\ell\colon N_{\RR} \to \RR$. We call an analytic function $\vartheta\colon N_\RR \to \TT$ a \emph{tropical theta function} with respect to $(Q, \ell)$ if $\vartheta$ satisfies the quasi-periodicity condition (see \cite[Section~5.1]{MZ08} and \cite[Section~3.3]{Su21}): 
\begin{equation}
\label{eqn:quasi:periodicity:0}
\vartheta(x + u^\prime)
= \vartheta(x) - Q(x, u^\prime) - \frac{1}{2} Q(u^\prime, u^\prime)
  + \ell(u^\prime)
\qquad \text{(for any $x \in N_{\RR}$ and $u^\prime \in M^\prime$)}. 
\end{equation}
The set of tropical theta functions with respect to $(Q, \ell)$ naturally has the structure of a $\TT$-semimodule.

Let $L(Q, \ell)$ be the tropical line bundle on $X$ obtained via the quotient construction in \eqref{eqn:action}. By construction, any tropical theta function with respect to $(Q, \ell)$ descends to a global analytic section of $L(Q, \ell)$. Conversely, the pullback of a global analytic section $s \in H^0(X, L(Q, \ell))$ can be naturally regarded as an analytic function on $N_{\RR}$, and in fact it is a tropical theta function with respect to $(Q, \ell)$. Thus we obtain a natural bijection between $H^0(X, L(Q, \ell))$ and the set of tropical theta functions on $N_{\RR}$ with respect to $(Q, \ell)$, which is an isomorphism of $\TT$-semimodules.

\subsection{Tropical algebraic dimension of a tropical abelian variety}
In this subsection, we prove that the tropical algebraic dimension of a tropical abelian variety equals its dimension. 

First, we recall the definition of a tropical abelian variety. We keep the notation from the previous subsections. In particular, a real torus means a real torus with an integral structure (see Terminology~\ref{terminology:int:str}). 

\begin{Definition}[polarization, tropical abelian variety]
A \emph{polarization} on $X = N_{\RR} / M'$ is a positive definite symmetric $\RR$-bilinear form $Q\colon N_\RR \times N_\RR \to \RR$ with $Q(M^\prime \times N) \subseteq \ZZ$. A real torus that admits a polarization is called a \emph{tropical abelian variety}. 
\QEND
\end{Definition}

We next recall explicit tropical theta functions on tropical abelian varieties, which will be used later. Let $M$, $N$, and $M' \subseteq N_{\RR}$ be as before. Let $Q$ be a polarization on a tropical abelian variety $X = N_\RR/M^\prime$ of dimension $n$. Since $Q(M^\prime \times N) \subseteq \ZZ$, we obtain a $\ZZ$-linear map 
\begin{equation}
\label{eqn:lambda:map}
\lambda\colon M^\prime \to M, \quad 
u^\prime \mapsto Q(u^\prime, \ndot). 
\end{equation}
By elementary divisor theory, there exists a unique tuple $(d_1, \ldots, d_n)$ of positive integers satisfying $d_1 \mid \cdots \mid d_n$ such that $\lambda$ can be represented by a diagonal matrix with diagonal entries $d_1, \ldots, d_n$. Since $\lambda$ is uniquely determined by $Q$, so is $(d_1, \ldots, d_n)$. This tuple is called the \emph{type} of $Q$. Note that the cokernel $M / \lambda(M')$ is a finite group. Let $\mathcal{B} \subseteq M$ be a complete system of representatives of $M/\lambda(M')$, so $|\mathcal{B}| = d_1 \cdots d_n$.

Identifying $N_{\RR}$ with $M'_\RR \colonequals M' \otimes_{\ZZ} \RR$, let $\lambda_{\RR}\colon N_{\RR} \to M_{\RR}$ be the $\RR$-linear extension of $\lambda$, which is an isomorphism. For $u' \in M'$ and $b \in \mathcal{B}$, we set $c(u', b) \colonequals \frac{1}{2} Q(u^\prime + \lambda_\RR^{-1}(b), u^\prime + \lambda_\RR^{-1}(b))$. Let $\langle\ndot, \ndot\rangle\colon M \times N_\RR \to \RR$ denote the canonical pairing. For any $b \in \mathcal{B}$, we define $\vartheta^{Q}_b\colon N_\RR \to \RR$ by 
\begin{equation}
\label{eqn:tropical}
\vartheta^{Q}_b(x) 
\colonequals \min_{u^\prime \in M^\prime} \left(
\langle \lambda(u') + b, x \rangle + c(u', b)
\right).
\end{equation}
Since $\langle \lambda(u') + b, x \rangle = Q(x, u^\prime + \lambda_\RR^{-1}(b))$, one sees that $\vartheta^{Q}_b$ is a tropical theta function with respect to $(Q, 0)$, which is studied in detail in \cite{Su21}. In particular, it defines an element of $H^0(X, L(Q, 0))$.

\begin{Theorem} \label{thm:AlgDim:TAV}
Let $X = N_{\RR} / M'$ be a tropical abelian variety. Then $a^{\trop}(X) = \dim(X)$.
\end{Theorem}

\Proof
Since $a^{\trop}(X) \leq \dim(X)$ by Proposition~\ref{prop:aX:leq:dimX}, it suffices to show the other inequality. Let $Q$ be a polarization on $X$. Replacing $Q$ by $2Q$ if necessary, we may assume that the type $(d_1, \ldots, d_n)$ of $Q$ 
satisfies $d_1 \geq 2$. Let $\lambda\colon M' \to M$ be the $\ZZ$-linear map induced by $Q$ in \eqref{eqn:lambda:map}, and we take a complete system of representatives $\mathcal{B} \subseteq M$ of $M / \lambda(M')$ such that $0 \in \mathcal{B}$.

Let $q : M \to M/d_1 M$ be the quotient map. Since we have a natural surjective homomorphism $M/\lambda (M') \to M / d_1 M$, there exist $b_1, \ldots, b_n \in \mathcal{B}$ such that $q(b_1), \ldots , q(b_n)$ form a basis of $M/d_1M$ as a free $\ZZ/d_1\ZZ$-module. We set $b_0 \colonequals 0 \in \mathcal{B}$.

Let $\pi\colon N_{\RR} \to X$ be the quotient map. We take a nonempty open subset $V \subseteq N_\RR$ such that $\rest{\vartheta_{b_j}^Q}{V}$ is an integral affine  function for any $j = 0 , 1, \ldots , n$ 
and that $\rest{\pi}{V}\colon V \to \pi(V)$ is an isomorphism. For each $j = 0, 1, \ldots, n$, there exists $u'_j \in M'$ such that on $V$,
\[
\vartheta^{Q}_{b_j}(x) 
= 
\langle \lambda(u'_j) + b_j, x \rangle + c(u'_j, b_j), 
\]
{\it i.e.}, the minimum on the right-hand side of \eqref{eqn:tropical} is attained at $u'_j$ on $V$. In particular, the linear part of $\vartheta^{Q}_{b_j}$ on $V$ is $\lambda(u'_j) + b_j$. 

For each $j = 0, \ldots, n$, let $s_j \in H^0(X, L(Q, 0))$ be the section corresponding to $\vartheta^{Q}_{b_j}$, {\it i.e.}, $\vartheta^{Q}_{b_j} = \pi^{\ast}(s_j)$. For $j = 1, \ldots, n$, set $f_j \colonequals s_j - s_0$. By Remark~\ref{remark:pullback:compatible1}, we have $\pi^{\ast}(f_j) = \pi^{\ast}(s_j) - \pi^{\ast}(s_0) = \vartheta^{Q}_{b_j} - \vartheta^{Q}_{b_0}$. For any $p \in V \subseteq N_{\RR}$, we identify the cotangent space $T_{\pi(p)}^{\ast} X$ with $M_{\RR}$ via $\pi$, equipped with the integral structure $M$. By Example~\ref{eg:NRR:linear:part}, under this identification, the linear part $(d f_j)(\pi(p))$ equals $\lambda(u'_j - u'_0) + b_j \in M \subseteq T_{\pi(p)}^{\ast} X$ for any $j$.
Since $q(b_1), \ldots, q(b_n)$ form a basis of $M/d_1M$ as a free $\ZZ/d_1\ZZ$-module, it follows that 
\[
\lambda(u'_1 - u'_0) + b_1, \ldots, \lambda(u'_n - u'_0) + b_n
\] 
are $\ZZ$-linearly independent in $M$.
Applying Lemma~\ref{lemma:sufficient:alg-indep} to $f_1, \ldots, f_n$, we conclude that they are algebraically independent. Since $f_1, \ldots, f_n \in \mathcal{M}^{\mathsf{e}}(X)^{\times}$ by definition, it follows that $a^{\trop}(X) \geq n = \dim(X)$.  This completes the proof.
\QED

In Corollary~\ref{cor:thm:algdim:1:bis}, we will see that the converse of Theorem~\ref{thm:AlgDim:TAV} also holds.

\subsection{Quotient tropical abelian varieties}
\label{subsec:max:quot:0}

We keep the notation from the previous subsections; let 
$X = N_\RR/M'$ be a real torus ({\it i.e.}, a real torus with an integral structure; see Terminology~\ref{terminology:int:str}), where $M$ is a free $\ZZ$-module of rank $n$, $N = \Hom(M, \ZZ)$, $N_{\RR} \colonequals \Hom(M, \RR)$, and $M'$ is a lattice in~$N_{\RR}$.  

\begin{Definition}[tropical PSD form]
Given a real torus $X = N_\RR/M'$, we call a positive semidefinite symmetric (PSD) $\RR$-bilinear form $Q\colon N_\RR \times N_\RR \to \RR$ satisfying $Q(M' \times N) \subseteq \ZZ$ a \emph{tropical PSD form} of $X$. 
\QEND
\end{Definition}
Throughout this subsection, let $Q$ be a tropical PSD form of $X$. 
We will construct a tropical abelian variety $\overline{X}^Q$ equipped with a surjective homomorphism $X \to \overline{X}^Q$ of real tori. In the next subsection, using $\overline{X}^Q$, we will construct the maximal quotient tropical abelian variety under $X$. 

We begin by defining the \emph{null space} of $N_{\RR}$ with respect to $Q$ as  
\begin{equation}
\label{eqn:null:space}
\mathrm{Null}_Q(N_{\RR})
\colonequals \{x \in N_\RR \mid \text{$Q(x, y) = 0$ for all $y \in N_\RR$}\}. 
\end{equation}
Then $\mathrm{Null}_Q(N_{\RR})$ is an $\RR$-linear subspace of $N_\RR$ of dimension $n - \rank(Q)$, and it coincides with the kernel of the natural $\RR$-linear map
\begin{equation} 
\label{eqn:PhiQ}
N_{\RR} \to \Hom_{\RR}(N_{\RR}, \RR),
\quad 
x \mapsto Q(\cdot, x).
\end{equation}
Let $\lambda\colon M' \to M$ be the natural $\ZZ$-linear map given by 
$u' \mapsto Q(u', \cdot)$ in \eqref{eqn:lambda:map}. 
Identifying $N_{\RR}$ with $M'_{\RR} \colonequals M' \otimes_{\ZZ} \RR$, the $\RR$-linear extension $\lambda_{\RR}\colon M'_{\RR} \to M_{\RR}$ coincides with the map in \eqref{eqn:PhiQ}. In particular, we have 
\begin{equation}
\label{eqn:null:Q:Ker:lambda}
\mathrm{Null}_{Q}(N_{\RR}) = \Ker(\lambda_{\RR}).
\end{equation}

To construct $\overline{X}^Q$ first as a real torus, we define 
\begin{equation}
\label{eqn:N:M':Q}
\overline{N_\RR}^Q
\colonequals N_\RR/\mathrm{Null}_Q(N_\RR) 
\quad\text{and}\quad 
\overline{M'}^Q 
\colonequals M'/(M' \cap \mathrm{Null}_Q(N_\RR)). 
\end{equation}

\begin{Lemma}
\label{lem:quot:real:torus:1}
With the notation above, $M' \cap \mathrm{Null}_Q(N_\RR)$ is a lattice in $\mathrm{Null}_Q(N_\RR)$, and $\overline{M'}^Q$ is a lattice in $\overline{N_\RR}^Q$. 
\end{Lemma}

\Proof
We have the commutative diagram 
\[
\begin{CD}
0 @>>> \Ker(\lambda) @>>> M' @>{\lambda}>> M 
\\
@. @VVV @VVV @VVV
\\
0 @>>> \mathrm{Null}_Q(N_\RR) @>>> N_\RR @>{\lambda_\RR}>> \Hom_\RR(N_\RR, \RR) 
\end{CD}
\]
where the rows are exact and the vertical arrows are given 
by tensoring $\RR$ over $\ZZ$, under the identifications $N_\RR = M'_\RR$ and $\Ker(\lambda_\RR) = \mathrm{Null}_Q(N_\RR)$ in~\eqref{eqn:null:Q:Ker:lambda}. 
Then $\Ker(\lambda)$ is a lattice in $\mathrm{Null}_Q(N_\RR)$. 
Since $M$ is torsion-free, the third vertical arrow $M \to \Hom_\RR(N_\RR, \RR)$ is injective, and thus $\Ker(\lambda) = M' \cap \mathrm{Null}_Q(N_{\RR})$. This proves the first assertion. 

The first assertion implies that the image of the natural inclusion 
$M'/(M' \cap \mathrm{Null}_Q(N_\RR)) 
\hookrightarrow N_\RR/\mathrm{Null}_Q(N_\RR)$ is a lattice, which gives the second assertion. 
\QED

Next, we endow $\overline{N_\RR}^Q$ with an integral structure. 
We set $\mathrm{Null}_Q(M) \colonequals (M/\lambda(M')) / (M/\lambda(M'))_{\mathrm{tors}}$. Further we define $\overline{M}^Q$ by the natural exact sequence
\begin{align} \label{align:exact:M}
\begin{CD}
0 @>>> \overline{M}^Q @>>> M @>>> \mathrm{Null}_Q(M) @>>> 0 .
\end{CD}
\end{align}
Then $\overline{M}^Q$ is a free $\ZZ$-module of rank equal to $\rank(Q)$. 

\begin{Lemma}
\label{lem:quot:real:torus:2}
With the notation above, 
$\Hom(\overline{M}^Q, \RR) = \overline{N_\RR}^Q$. Thus 
$\overline{M}^Q$ gives an integral structure on $\overline{N_\RR}^Q$. 
\end{Lemma}

\Proof
We note that $\Hom(M', \RR) = \Hom_\RR(M'_\RR, \RR) = \Hom_\RR(N_\RR, \RR)$. 
Then, applying $\Hom(-, \RR)$ to the exact sequence 
$M' \overset{\lambda}{\to} M \to M/\lambda(M') \to 0$, 
we obtain the exact sequence 
\[
\begin{CD}
0 @>>> \Hom(M/\lambda(M'), \RR) @>>> N_\RR @>>> \Hom_\RR(N_\RR, \RR)
\end{CD}
\]
of $\RR$-linear spaces. Here, the map $N_\RR \to \Hom_\RR(N_\RR, \RR)$ coincides with the one in \eqref{eqn:PhiQ}. Thus $\mathrm{Null}_Q(N_{\RR}) = 
\Hom(M/\lambda(M'), \RR) = \Hom(\mathrm{Null}_Q(M), \RR)$. 
Applying $\Hom(-, \RR)$ to the short exact sequence (\ref{align:exact:M})
of free $\ZZ$-modules,
we obtain an exact sequence 
\[
\begin{CD}
0 @>>> \mathrm{Null}_Q(N_{\RR}) @>>> N_{\RR} @>>> \Hom(\overline{M}^Q, \RR) @>>> 0
\end{CD}
\]
of $\RR$-linear spaces. It follows that 
$\Hom(\overline{M}^Q, \RR) = 
N_{\RR}/\mathrm{Null}_Q(N_{\RR}) = 
\overline{N_\RR}^Q$. 
\QED

We keep the notation above. By Lemmas~\ref{lem:quot:real:torus:1} and \ref{lem:quot:real:torus:2}, 
$\overline{N_\RR}^Q/\overline{M'}^Q$ is a real torus with integral structure $\overline{M}^Q$. By Proposition~\ref{prop:basics} below, we see that it is a tropical abelian variety, and thus we make the following definition.

\begin{Definition}[quotient tropical abelian variety]
\label{def:quotient:real:torus}
Let $X = N_\RR/M'$ be a real torus and let $Q$ be a tropical PSD form of $X$. 
We set
\[
\overline{X}^Q \colonequals 
\overline{N_\RR}^Q/\overline{M'}^Q
\]
and call this  the \emph{quotient tropical abelian variety} of $X$ corresponding to $Q$
\QEND
\end{Definition}

Note that the natural quotient map $N_\RR \to \overline{N_\RR}^Q$ induces a surjective homomorphism $X \to \overline{X}^Q$. 

\begin{Proposition} \label{prop:basics}
With the notation above, the following hold.
\begin{enumerate}
\item
We have $\dim\big(\overline{X}^Q\big) = \rank(Q)$.
\item
There exists a unique tropical PSD form $\overline{Q}\colon \overline{N_{\RR}}^Q \times \overline{N_{\RR}}^Q \to \RR$ of $\overline{X}^Q$ whose pullback along the canonical morphism $X \to \overline{X}^Q$ equals $Q$. Further, $\overline{Q}$ is positive definite, {\it i.e.}, $\overline{Q}$ is a polarization on $\overline{X}^Q$.
\end{enumerate}
\end{Proposition}

\Proof
Since 
$\dim\big(\overline{X}^Q\big) =  \dim(N_{\RR}) - \dim(\mathrm{Null}_Q(N_{\RR})) 
= \rank(Q)$, assertion (1) holds. By construction, $Q$ descends uniquely to a symmetric $\RR$-bilinear form $\overline{Q}\colon \overline{N_{\RR}}^Q \times \overline{N_{\RR}}^Q \to \RR$ whose pullback to $N_{\RR}$ equals $Q$. Since $Q$ is positive semidefinite with null space $\mathrm{Null}_Q(N_{\RR})$, $\overline{Q}$ is positive definite. Let $\overline{N}^Q \colonequals \Hom(\overline{M}^Q, \ZZ)$. Since $\mathrm{Null}_Q(M)$ is a free $\ZZ$-module, the inclusion $\overline{M}^Q \hookrightarrow M$ induces a surjection $N \to \overline{N}^Q$. For any $\overline{u'} \in \overline{M'}^Q$ and $\overline{v} \in \overline{N}^Q$, choosing lifts $u' \in M'$ and $v \in N$ under the canonical surjections $M' \to \overline{M'}^Q$ and $N \to \overline{N}^Q$, we have $\overline{Q}(\overline{u'}, \overline{v}) = Q(u', v) \in \ZZ$. This proves~(2).
\QED

\begin{Remark}
As in the proof of Lemma~\ref{lem:quot:real:torus:2}, we have $\Hom(\mathrm{Null}_Q(M), \RR) = \mathrm{Null}_Q(N_{\RR})$, and thus $\mathrm{Null}_Q(M)$ defines an integral structure on $\mathrm{Null}_Q(N_{\RR})$. 
We set $\mathrm{Null}_Q(X) \colonequals \mathrm{Null}_Q(N_{\RR})/(M' \cap \mathrm{Null}_Q(N_{\RR}))$. By the first statement of Lemma~\ref{lem:quot:real:torus:1}, $\mathrm{Null}_Q(X)$ is a real torus with 
integral structure $\mathrm{Null}_Q(M)$. By construction, we have the exact sequence 
\[
\begin{CD}
0 @>>> \mathrm{Null}_Q(X) @>>> X @>>> \overline{X}^Q @>>> 0
\end{CD}
\]
of homomorphisms of real tori. 
\QEND
\end{Remark}

\subsection{Maximal quotient tropical abelian varieties}
\label{subsec:max:quot}

In this subsection, for a real torus $X$ ({\it i.e.}, a real torus with an integral structure; see Terminology~\ref{terminology:int:str}), we construct a tropical abelian variety $\overline{X}^+$ equipped with a surjective homomorphism $p^+\colon X \to \overline{X}^+$ that has the following universal property: any homomorphism from $X$ to a tropical abelian variety uniquely factors through $\overline{X}^+$. We will call such an $\overline{X}^+$ a maximal quotient tropical abelian variety of $X$.

We keep the notation from the previous subsections. For a real torus $X = N_\RR/M'$ of dimension~$n$, we consider the set 
\begin{equation} \label{align:maximal:element}
\{\rank(Q) \mid \text{$Q$ is a tropical PSD form of $X$}\},  
\end{equation}
which is a finite subset of $\{0, 1, \ldots, n\}$. 

\begin{Lemma} \label{lemma:maximal:null}
Let $X = N_{\RR} / M'$ be a real torus and let $Q_0$ be a tropical PSD form of $X= N_{\RR} / M'$ attaining the maximum of \eqref{align:maximal:element}. Then for any tropical PSD form $Q$ of $X$, we have 
\begin{equation}
\label{eqn:lemma:maximal:null} 
\mathrm{Null}_{Q_0 + Q}(N_{\RR}) = \mathrm{Null}_{Q_0}(N_{\RR}) \quad \text{and} \quad 
\mathrm{Null}_{Q_0}(N_{\RR}) \subseteq \mathrm{Null}_{Q}(N_{\RR}).
\end{equation} 
In particular, if $Q$ also attains the maximum of \eqref{align:maximal:element}, then $\mathrm{Null}_{Q_0}(N_{\RR}) = \mathrm{Null}_{Q}(N_{\RR})$.
\end{Lemma}

\Proof
If $Q'$ is a tropical PSD form of $X$, then we have 
\[
\mathrm{Null}_{Q'}(N_{\RR}) = \{x \in N_{\RR} \mid Q'(x, x) = 0\}.
\]
Since $Q_0$ and $Q$ are positive semidefinite, for any $x \in N_{\RR}$, we have $(Q_0 + Q)(x, x) = 0$ if and only if $Q_0(x, x) = 0$ and $Q(x, x) = 0$. Thus $\mathrm{Null}_{Q_0 + Q}(N_{\RR}) = \mathrm{Null}_{Q_0}(N_{\RR}) \cap \mathrm{Null}_{Q}(N_{\RR})$. 
Since $Q_0 + Q$ is also a tropical PSD form of $X$, the maximality of $\rank(Q_0)$ implies that 
\[
\dim \mathrm{Null}_{Q_0 + Q}(N_{\RR}) = n - \rank(Q_0 + Q) \geq n - \rank(Q_0) = \dim \mathrm{Null}_{Q_0}(N_{\RR}),
\]
and thus we obtain \eqref{eqn:lemma:maximal:null}.  
For the last assertion, it suffices to interchange $Q_0$ and $Q$. 
\QED

\begin{Proposition} \label{prop:max:quot:univ}
Let $X = N_{\RR} / M'$ be a real torus. Then
there exists a pair $(\overline{X}^+\!,\, p^+)$ consisting of a tropical abelian variety $\overline{X}^+$ and a homomorphism $p^+\colon X \to \overline{X}^+$ with the following universal property\textup{:} for any tropical abelian variety $Y$ and any homomorphism $f\colon X \to Y$ of real tori, 
there exists a unique homomorphism $f^+\colon \overline{X}^+ \to Y$ such that $f = f^+ \circ p^+$. 
\end{Proposition}

\Proof
We take a tropical PSD form $Q_0$ of $X$ attaining the maximum of \eqref{align:maximal:element}. Set 
\begin{align}
\label{eqn:prop:max:quot:univ}
& \overline{N_\RR}^+ \colonequals \overline{N_\RR}^{Q_0} 
= 
N_\RR/\mathrm{Null}_{Q_0}(N_\RR), \quad  
\overline{M'}^+ \colonequals \overline{M'}^{Q_0}  = M'/(M' \cap \mathrm{Null}_{Q_0}(N_\RR)), \\
\notag
& \overline{X}^{+} \colonequals \overline{X}^{Q_0} = \overline{N_\RR}^{Q_0}/\overline{M'}^{Q_0}, 
\end{align} 
and let $p^+\colon X \to \overline{X}^+$ be the canonical surjective homomorphism. Recall from Definition~\ref{def:quotient:real:torus} that~$\overline{X}^+$ is a tropical abelian variety.

Let $Y = N_{1\,\RR}/M'_{1}$ be a tropical abelian variety with integral structure $M_1$ and let $f\colon X \to Y$ be a homomorphism of real tori. We take a polarization $Q_Y$ on $Y$. The pullback $Q_Y'$ of $Q_Y$ by $f$ is a tropical PSD form of $X$, and thus $\mathrm{Null}_{Q_0}(N_{\RR}) \subseteq \mathrm{Null}_{Q_Y'}(N_{\RR})$ by Lemma~\ref{lemma:maximal:null}. 

Let $\widetilde{f}\colon N_{\RR} \to N_{1\,\RR}$ be the $\RR$-linear lift of $f$. Since $Q_Y$ is positive definite on $N_{1\,\RR}$, we have $\Ker(\widetilde{f}) = \mathrm{Null}_{Q_Y'}(N_{\RR})$, and hence $\widetilde{f}(\mathrm{Null}_{Q_0}(N_{\RR})) = 0$. It follows that $\widetilde{f}$ descends to an $\RR$-linear map $\overline{N_{\RR}}^+ \to N_{1\,\RR}$ respecting the integral structures. Since $\widetilde{f}(M') \subseteq M'_{1}$, this map descends further to a homomorphism $f^+\colon \overline{X}^+ \to Y$ of real tori such that $f = f^+ \circ p^+$. Since $p^+$ is surjective, 
we obtain the uniqueness of $f^+$.   
\QED

\begin{Remark} \label{remark:maximal:quotient}
We keep the setting of Proposition~\ref{prop:max:quot:univ}.
\begin{enumerate}
\item
By the universal property, the pair $(\overline{X}^+\!,\, p^+)$ in Proposition~\ref{prop:max:quot:univ} is unique up to canonical isomorphism, and $p^+$ is surjective by construction. 
\item
Let $Q$ be any tropical PSD form of $X$ attaining the maximum of \eqref{align:maximal:element}. 
By Lemma~\ref{lemma:maximal:null}, the natural homomorphism $X \to \overline{X}^Q$ coincides with $p^+\colon X \to \overline{X}^+$ constructed above. By Proposition~\ref{prop:basics}, we have
\[
\dim(\overline{X}^+) = \max\{\rank(Q) \mid \text{$Q$ is a tropical PSD form of $X$}\}. 
\]
\item
A tropical PSD form $Q$ of $X$ defines a polarization if and only if $\rank(Q) = \dim(X)$. By~(2), we have $\dim(\overline{X}^+) = \dim(X)$ if and only if $X$ is a tropical abelian variety. If this is the case, then $X = \overline{X}^+$ by construction.
\QEND
\end{enumerate}
\end{Remark}

In view of Proposition~\ref{prop:max:quot:univ} and Remark~\ref{remark:maximal:quotient}, we make the following definition.

\begin{Definition}[maximal quotient tropical abelian variety]
\label{def:max:quotient}
We call $\overline{X}^+$ equipped with the surjective homomorphism 
$p^+\colon X \to \overline{X}^+$ in Proposition~\ref{prop:max:quot:univ} the \emph{maximal quotient tropical abelian variety} of $X$. By slight abuse of notation, we often say that $(\overline{X}^+\!,\, p^+)$ is the maximal quotient tropical abelian variety of $X$.
\QEND
\end{Definition}

The following proposition shows that the operations of taking the maximal quotient tropical abelian variety and of taking direct products commute. 

\begin{Proposition} \label{prop:direct:product:maximal:quotient}
Let $X_1$ and $X_2$ be real tori. Then we have 
\[
\overline{X_1 \times X_2}^+ = \overline{X_1}^+ \times \overline{X_2}^+.
\]
\end{Proposition}

\Proof
For $i=1,2$, we write $X_i = N_{i\,\RR} / M'_i$. We take a tropical PSD form $Q_i$ of $X_i$ such that $\overline{X_i}^+ = \overline{X_i}^{Q_i}$. We set $X = X_1 \times X_2$, $N_{\RR} = N_{1\,\RR} \times N_{2\,\RR}$, and $M' \colonequals M'_1 \times M'_2$. Then $X = N_{\RR} / M'$. Let $q_i\colon X \to X_i$ denote the $i$th projection for $i=1,2$. Then $Q \colonequals q_1^*Q_1 + q_2^*Q_2$ is a tropical PSD form of $X$. Now we take a tropical PSD form $Q_0$ of $X_1 \times X_2$ such that $\overline{X_1 \times X_2}^+ = \overline{X_1 \times X_2}^{Q_0}$. Replacing $Q_0$ by $Q_0+Q$ if necessary, we may assume that $Q_0(x, x) \geq Q(x, x)$ for any $x \in N_{\RR}$. By Lemma~\ref{lemma:maximal:null}, we have 
\[
\mathrm{Null}_{Q_0}(N_{\RR}) \subseteq \mathrm{Null}_{Q}(N_{\RR}) = \mathrm{Null}_{Q_1}(N_{1\,\RR}) \times \mathrm{Null}_{Q_2}(N_{2\,\RR}).
\] 

We claim that this inclusion is an equality. 
We argue by contradiction and assume that the inclusion is strict. We consider the quotient map
\[
N_{\RR} \to N_{\RR} / \mathrm{Null}_{Q_0}(N_{\RR}).
\]
Then $Q_0$ descends uniquely to a positive definite symmetric $\RR$-bilinear form $\overline{Q_0}$ on $N_{\RR} / \mathrm{Null}_{Q_0}(N_{\RR})$. Let $V_1$ and $V_2$ be the images of $N_{1\,\RR} \times \{0\} \subseteq N_{\RR}$ and $\{0\} \times N_{2\,\RR} \subseteq N_{\RR}$ under this quotient map, respectively. By our assumption, we have
\begin{align*}
\dim(N_{\RR} / \mathrm{Null}_{Q_0}(N_{\RR})) &> \dim(N_{\RR} / \mathrm{Null}_{Q}(N_{\RR})) \\
&=
\dim(N_{1\,\RR} / \mathrm{Null}_{Q_1}(N_{1\,\RR})) + \dim(N_{2\,\RR} / \mathrm{Null}_{Q_2}(N_{2\,\RR})).
\end{align*}
Since $V_1 + V_2 = N_{\RR} / \mathrm{Null}_{Q_0}(N_{\RR})$, we have 
\[
\dim(V_1) + \dim(V_2) > \dim(N_{1\,\RR} / \mathrm{Null}_{Q_1}(N_{1\,\RR})) + \dim(N_{2\,\RR} / \mathrm{Null}_{Q_2}(N_{2\,\RR})). 
\]
Thus we have $\dim(V_1) > \dim(N_{1\,\RR} / \mathrm{Null}_{Q_1}(N_{1\,\RR}))$ or $\dim(V_2) > \dim(N_{2\,\RR} / \mathrm{Null}_{Q_2}(N_{2\,\RR}))$. Without loss of generality, we assume that $\dim(V_1) > \dim(N_{1\,\RR} / \mathrm{Null}_{Q_1}(N_{1\,\RR}))$. Since $\overline{Q_0}$ is positive definite, its restriction $\rest{\overline{Q_0}}{V_1 \times V_1}$ is also positive definite, so $\rank\big(\rest{\overline{Q_0}}{V_1 \times V_1}\big) = \dim(V_1)$. It follows that the pullback of $\rest{\overline{Q_0}}{V_1 \times V_1}$ by the natural surjection $N_{1\,\RR} \to V_1$ is a tropical PSD form of $X_1$ of rank $\dim(V_1)$, which is strictly larger than $\dim(N_{1\,\RR} / \mathrm{Null}_{Q_1}(N_{1\,\RR})) = \rank(Q_1)$. This contradicts the choice of $Q_1$. 

Thus we have $\mathrm{Null}_{Q_0}(N_{1\,\RR} \times N_{2\,\RR}) = \mathrm{Null}_{Q_1}(N_{1\,\RR}) \times \mathrm{Null}_{Q_2}(N_{2\,\RR})$. Then the construction in the proof of Proposition~\ref{prop:max:quot:univ} gives $\overline{X_1 \times X_2}^+ = \overline{X_1}^+ \times \overline{X_2}^+$.
\QED

In the remainder of this subsection, we study how tropical line bundles behave when we take the maximal quotient tropical abelian variety. Let $X = N_\RR/M'$ be a real torus and let $L(Q, \ell)$ be a tropical line bundle on $X$, where $Q$ is a tropical PSD form of $X$ and $\ell\colon N_{\RR} \to \RR$ is an $\RR$-linear map. Since $M$ is a free $\ZZ$-module of finite rank and $N_{\RR} = \Hom(M, \RR)$, we may regard $\ell$ as an element of $M_{\RR} = M \otimes_{\ZZ} \RR$. Let $\lambda\colon M' \to M$ be the $\ZZ$-linear map induced by $Q$ in \eqref{eqn:lambda:map} and let $\lambda_\RR\colon M'_\RR \to M_\RR$ be its $\RR$-linear extension.

\begin{Proposition}[cf. {\cite[\S3.5]{Su21}}]
\label{prop:adap}
With the notation above, assume that $\ell \in \mathrm{Im}(\lambda_{\RR})$. Let $(\overline{X}^+\!,\, p^+)$ be the maximal quotient tropical abelian variety of $X$. We write $\overline{X}^+ = \overline{N_{\RR}}^+ / \overline{M'}^+$ as in \eqref{eqn:prop:max:quot:univ}. 
Then there exists a tropical line bundle $\overline{L}^+$ on $\overline{X}^+$ such that $L(Q, \ell) \cong (p^+)^*\big(\overline{L}^+\big)$. Further, for any $s \in H^0(X, L(Q, \ell))$, there exists $\overline{s}^+ \in H^0\big(\overline{X}^+\!,\, \overline{L}^+\big)$ such that $s = (p^+)^*(\overline{s}^+)$ under this isomorphism. 
\end{Proposition}

\Proof
Recall that $\overline{N_{\RR}}^Q \colonequals N_{\RR} / \mathrm{Null}_Q(N_{\RR})$, $\overline{M'}^Q \colonequals M'/(M' \cap \mathrm{Null}_Q(N_{\RR}))$, and $\overline{X}^Q \colonequals \overline{N_{\RR}}^Q / \overline{M'}^Q$. 
Let $f\colon X \to \overline{X}^Q$ denote the natural surjective homomorphism and let $\overline{Q}$ be the polarization on $\overline{X}^Q$ obtained as the descent of $Q$ in Proposition~\ref{prop:basics}. Since $\ell \in \mathrm{Im}(\lambda_{\RR})$ and $Q$ is symmetric, $\ell$ vanishes identically on $\mathrm{Null}_{Q}(N_{\RR})$ and thus descends to a unique $\RR$-linear map $\overline{\ell}\colon \overline{N_{\RR}}^Q \to \RR$. 
 
By the universal property of $(\overline{X}^+\!,\, p^+)$, there exists a unique homomorphism $f^+\colon \overline{X}^+ \to \overline{X}^Q$ such that $f = f^+ \circ p^+$. Let $\big(\overline{Q}^+\!,\, \overline{\ell}^+\big)$ be the pullback of $\left(\overline{Q}, \overline{\ell}\right)$ by $f^+$. Then $(Q, \ell) = (p^+)^* \big(\overline{Q}^+\!,\, \overline{\ell}^+\big)$. We set $\overline{L}^+ \colonequals L(\overline{Q}^+\!,\, \overline{\ell}^+)$. Then the quotient construction of tropical line bundles gives $L(Q, \ell) \cong (p^+)^*(L(\overline{Q}^+\!,\, \overline{\ell}^+)) = (p^+)^*\big(\overline{L}^+\big)$.

Let $s \in H^0(X, L(Q, \ell))$ and let $\vartheta\colon N_\RR \to \RR$ be the corresponding tropical theta function. For any $x \in N_{\RR}$ and $u' \in M'$, $\vartheta$ satisfies
\[
\vartheta(x + u')
= \vartheta(x) - Q(x, u') - \frac{1}{2} Q(u', u')
  + \ell(u').
\]
If $u' \in \Ker(\lambda)$, then $u' \in \Ker(\lambda_\RR) = \mathrm{Null}_{Q}(N_{\RR})$ by~\eqref{eqn:null:Q:Ker:lambda}, so $Q(x, u') = 0$ for any $x \in N_{\RR}$. We also have $\ell(u') = 0$, since $\ell \in \mathrm{Im}(\lambda_{\RR})$. It follows that $\vartheta(x + u') = \vartheta(x)$ for any $x \in N_{\RR}$ and $u' \in \Ker(\lambda)$. 
Since $\vartheta$ is an $\RR$-valued concave function on $N_{\RR}$ that is invariant under translation by the lattice $\Ker(\lambda)$ of $\mathrm{Null}_{Q}(N_{\RR})$, it is invariant under translation by the entire subspace $\mathrm{Null}_{Q}(N_{\RR}) = \Ker(\lambda_{\RR})$ and thus descends to a unique function $\overline{\vartheta}\colon \overline{N_{\RR}}^Q \to \RR$.

The quasi-periodicity of $\vartheta$ implies that for any $\overline{x} \in \overline{N_\RR}^Q$ and $\overline{u'} \in \overline{M'}^Q$, we have 
\[
\overline{\vartheta}(\overline{x} + \overline{u'})
= \overline{\vartheta}(\overline{x}) - \overline{Q}(\overline{x}, \overline{u'}) - \frac{1}{2} \overline{Q}(\overline{u'}, \overline{u'})
  + \overline{\ell}(\overline{u'}).
\]
Let $\overline{s} \in H^0\big(\overline{X}^Q, L(\overline{Q}, \overline{\ell})\big)$ be the global analytic section corresponding to $\overline{\vartheta}$ and let $\widetilde{f}\colon N_{\RR} \to \overline{N_{\RR}}^Q$ be the $\RR$-linear lift of $f\colon X \to \overline{X}^Q$. Since $\widetilde{f}^*(\overline{\vartheta}) = \vartheta$, we have $f^*(\overline{s}) = s$. We set $\overline{s}^+ \colonequals (f^+)^*(\overline{s}) \in H^0\big(\overline{X}^+\!,\, L\big(\overline{Q}^+\!,\, \overline{\ell}^+\big)\big) = H^0\big(\overline{X}^+\!,\, \overline{L}^+\big)$. Then $(p^+)^*(\overline{s}^+) = s$, which completes the proof.
\QED

\subsection{Tropical algebraic dimensions of real tori}
\label{subsec:alg:dim:real:tori}

As before, let $X = N_\RR/M^\prime$ be a real torus ({\it i.e.}, a real torus with an integral structure; see Terminology~\ref{terminology:int:str}). 
Let $p^+\colon X \to \overline{X}^+$ be the maximal quotient tropical abelian variety of $X$ and write $\overline{X}^+ = \overline{N_{\RR}}^+ / \overline{M'}^+$ as in \eqref{eqn:prop:max:quot:univ}. 
By Proposition~\ref{prop:pullback:meromorphic:mathsfc},~$p^+$ induces a natural homomorphism $(p^+)^{\ast}\colon \mathcal{M}^{\mathsf{e}}(\overline{X}^+) \to \mathcal{M}^{\mathsf{e}}(X)$ of $\TT$-semialgebras.

\begin{Theorem}
\label{thm:algdim:1}
With the above notation, the map $(p^+)^{\ast}\colon \mathcal{M}^{\mathsf{e}}(\overline{X}^+) \to \mathcal{M}^{\mathsf{e}}(X)$ is an isomorphism of $\TT$-semifields. 
\end{Theorem}

\Proof
Since $p^+$ is surjective, $(p^+)^\ast$ is injective. 
We show the  surjectivity of $(p^+)^\ast$. 
First, denoting by $+\infty$ the function that is identically $+\infty$, we have 
$(p^+)^\ast(+\infty) = +\infty$. 

Next, we take any $f \in \mathcal{M}^{\mathsf{e}}(X)^{\times} = \mathcal{M}^{\mathsf{e}}(X) \setminus \{+\infty\}$. By the definition of $\mathcal{M}^{\mathsf{e}}(X)$, $f$ is the difference of two nontrivial global analytic sections of a tropical line bundle on $X$. By Theorem~\ref{thm:trop:Appell:Humbert} and \cite[Remark~29]{Su21}, there exist a pair $(Q, \ell)$ of a tropical PSD form $Q$ of $X$ and an $\RR$-linear form $\ell\colon N_\RR \to \RR$ and sections $s_1, s_2 \in H^0(X, L(Q, \ell)) \setminus \{+\infty\}$ such that $f = s_1 - s_2$. We have $\ell \in \mathrm{Im}(\lambda_\RR) + M$ by \cite[Theorem~39~(2)]{Su21}, and by Theorem~\ref{thm:trop:Appell:Humbert}, we may assume that $\ell \in \mathrm{Im}(\lambda_\RR)$. By Proposition~\ref{prop:adap}, there exist a tropical line bundle $\overline{L}$ on $\overline{X}^+$, sections $\overline{s}_1, \overline{s}_2 \in H^0(\overline{X}^+\!,\, \overline{L}) \setminus \{+\infty\}$, and an isomorphism $(p^+)^{\ast}(\overline{L}) \cong L(Q, \ell)$ under which $s_i = (p^+)^{\ast}(\overline{s}_i)$ for $i = 1, 2$. We set $\overline{f} \colonequals \overline{s}_1 - \overline{s}_2 \in \mathcal{M}^{\mathsf{e}}(\overline{X}^+)$. By  Remark~\ref{remark:pullback:compatible1}, we get 
\[
f = s_1 - s_2 = (p^+)^{\ast}(\overline{s}_1) - (p^+)^{\ast}(\overline{s}_2) = (p^+)^{\ast}(\overline{f}).
\]
We conclude that $(p^+)^{\ast}\colon \mathcal{M}^{\mathsf{e}}(\overline{X}^+) \to \mathcal{M}^{\mathsf{e}}(X)$ is surjective. 
\QED

\begin{Corollary}
\label{cor:thm:algdim:1}
Let $X$ be a real torus and let $X \to \overline{X}^+$ be its maximal quotient tropical abelian variety. Then $a^{\trop}(X) = \dim(\overline{X}^+)$.
\end{Corollary}

\Proof
By Theorems~\ref{thm:algdim:1} and~\ref{thm:AlgDim:TAV}, we have $a^{\trop}(X) = a^{\trop}(\overline{X}^+) = \dim(\overline{X}^+)$.
\QED

\begin{Corollary}
\label{cor:thm:algdim:1:bis}
Let $X$ be a real torus. 
Then $X$ is a tropical abelian variety if and only if $a^{\trop}(X) = \dim(X)$.
\end{Corollary}

\Proof
The ``only if'' direction is given by Theorem~\ref{thm:AlgDim:TAV}, while the ``if'' direction follows from Corollary~\ref{cor:thm:algdim:1} and Remark~\ref{remark:maximal:quotient}.
\QED

\begin{Corollary} \label{cor:additive:alg:dim}
Let $X_1$ and $X_2$ be real tori. Then $a^{\trop}(X_1 \times X_2) = a^{\trop}(X_1) + a^{\trop}(X_2)$.
\end{Corollary}

\Proof
By Corollary~\ref{cor:thm:algdim:1} and Proposition~\ref{prop:direct:product:maximal:quotient}, we compute 
\[
a^{\trop}(X_1 \times X_2) = \dim(\overline{X_1 \times X_2}^+) = \dim(\overline{X_1}^+) + \dim(\overline{X_2}^+) = a^{\trop}(X_1) + a^{\trop}(X_2),
\]
as desired.
\QED

\begin{Example}
\label{eg:lin:indep:0}
Let $N \colonequals \ZZ^n$ and $M^\prime \colonequals \ZZ^n$ and set $X \colonequals N_\RR/M^\prime = \RR^n/\ZZ^n$. The standard inner product $Q$ on $N_\RR = \RR^n$ defines a polarization on $X$. Thus $X$ is a tropical abelian variety of dimension $n$. We have $a^{\mathrm{trop}}(X) = n$. 
\QEND
\end{Example}

\begin{Example}
\label{eg:lin:indep:1}
Let $n \geq 2$ and set $N \colonequals \ZZ^n$, so $N_\RR = \RR^n$. We choose a basis $\mathsf{p}_1, \ldots, \mathsf{p}_n \in \RR^n$ of $\RR^n$ and define a lattice $\mathsf{P} \colonequals \ZZ \mathsf{p}_1 + \cdots + \ZZ \mathsf{p}_n \subseteq \RR^n$. Consider the real torus $X \colonequals N_\RR/\mathsf{P} = \RR^n/\mathsf{P}$. We claim that if $\mathsf{p}_1, \ldots, \mathsf{p}_n$ are very general, then $a^{\mathrm{trop}}(X) = 0$.  
Indeed, let $\mathsf{e}_1, \ldots, \mathsf{e}_n$ be the standard vectors of $\RR^n$ and let $Q$ be a positive semidefinite symmetric $\RR$-bilinear form on $\RR^n$ satisfying $Q(\mathsf{P} \times \ZZ^n) \subseteq \ZZ$. We set $c_{ij} = Q(\mathsf{p}_i, \mathsf{e}_j)$ and $C = (c_{ij}) \in M(n, n; \ZZ)$. Writing $Q^{\mathrm{mtrx}} = \begin{pmatrix} Q(\mathsf{e}_i, \mathsf{e}_j) \end{pmatrix}_{i, j} \in M(n, n; \RR)$ and $P = \begin{pmatrix} \mathsf{p}_1 & \ldots & \mathsf{p}_n \end{pmatrix} \in M(n, n; \RR)$, we have $C = P^\top Q^{\mathrm{mtrx}}$, and thus $Q^{\mathrm{mtrx}} = (P^\top)^{-1} C$. We write $(P^\top)^{-1} = \begin{pmatrix} r_{ij} \end{pmatrix}_{i,j}$. Since $Q^{\mathrm{mtrx}}$ is symmetric, for any $i, j \in [n]$ we have
\begin{equation}
\label{eqn:lin:indep}
\sum_{k=1}^n r_{ik} c_{kj} = \sum_{k=1}^n r_{jk} c_{ki}.
\end{equation}
Assume that the $n^2$ real numbers $r_{ij}$ ($i, j \in [n]$) are $\QQ$-linearly independent. By \eqref{eqn:lin:indep} for $i \neq j$, we obtain $c_{kj} = 0$ for any $k \in [n]$. It follows that $C = 0$, so $Q = 0$. By Corollary~\ref{cor:thm:algdim:1} and Remark~\ref{remark:maximal:quotient}, we conclude $a^{\mathrm{trop}}(X) = 0$. 
\QEND
\end{Example}

\begin{Example}
\label{eg:lin:indep:2}
Let $N \colonequals \ZZ^2$, so $N_\RR = \RR^2$. We set 
\[
\mathsf{p}_1 = \begin{pmatrix} 1 \\ 0 \end{pmatrix}, 
\qquad
\mathsf{p}_2 = \begin{pmatrix} -\sqrt{2/3} \\ 1/\sqrt{3} \end{pmatrix} \in \RR^2. 
\]
We define $\mathsf{P} \colonequals \ZZ \mathsf{p}_1 + \ZZ \mathsf{p}_2$ and consider the real torus $X \colonequals N_\RR/\mathsf{P} = \RR^2/\mathsf{P}$. We show that $a^{\mathrm{trop}}(X) = 1$. 
Indeed, let $\mathsf{e}_1, \mathsf{e}_2$ be the standard vectors of $\RR^2$ and let $Q$ be a positive semidefinite symmetric $\RR$-bilinear form on $\RR^2$ with $Q(\mathsf{P} \times \ZZ^2) \subseteq \ZZ$. We set $c_{ij} = Q(\mathsf{p}_i, \mathsf{e}_j)$, $C = (c_{ij}) \in M(2, 2; \ZZ)$, $Q^{\mathrm{mtrx}} = \begin{pmatrix} Q(\mathsf{e}_i, \mathsf{e}_j) \end{pmatrix}_{i, j} \in M(2, 2; \RR)$, and $P = \begin{pmatrix} \mathsf{p}_1 & \mathsf{p}_2 \end{pmatrix} \in M(2, 2; \RR)$. We again have $Q^{\mathrm{mtrx}} = (P^\top)^{-1} C$. We write $(P^\top)^{-1} = \begin{pmatrix} r_{ij} \end{pmatrix}_{i,j}$. A direct computation gives
\[
r_{11} = 1, \quad r_{12} = 0, \quad r_{21} = \sqrt{2}, \quad r_{22} = \sqrt{3}. 
\]
Since $Q^{\mathrm{mtrx}}$ is symmetric, we have $c_{12} = \sqrt{2} c_{11} + \sqrt{3} c_{21}$. Since $c_{11}, c_{12}, c_{21} \in \ZZ$, it follows that $c_{11} = c_{12} = c_{21} = 0$. Thus $\rank(Q^{\mathrm{mtrx}}) = \rank((P^\top)^{-1} C) = \rank(C) \leq 1$. By Corollary~\ref{cor:thm:algdim:1} and Remark~\ref{remark:maximal:quotient},  we have $a^{\mathrm{trop}}(X) \leq 1$. 

On the other hand, we define
\[
Q_1^{\mathrm{mtrx}} = (P^\top)^{-1} \begin{pmatrix} 0 & 0 \\ 0 & 1 \end{pmatrix} = \begin{pmatrix} 0 & 0 \\ 0 & \sqrt{3} \end{pmatrix}, 
\]
and let $Q_1$ be the positive semidefinite symmetric $\RR$-bilinear form on $\RR^2$ represented by $Q_1^{\mathrm{mtrx}}$. Then $Q_1(\mathsf{P} \times \ZZ^2) \subseteq \ZZ$ and $\rank(Q_1^{\mathrm{mtrx}}) = 1$. Corollary~\ref{cor:thm:algdim:1} and Remark~\ref{remark:maximal:quotient} tell us that $a^{\mathrm{trop}}(X) \geq 1$. We conclude $a^{\mathrm{trop}}(X) = 1$. 
\QEND
\end{Example}

\medskip
\noindent
{\sl Proof of Theorem~\ref{thm:intro:n:geq:2}~(2):}\quad
Let $n \geq 2$ and $0 \leq k \leq n$. 
If $k = n$, then as indicated by Example~\ref{eg:lin:indep:0}, there exists a tropical abelian variety of dimension $n$, and the assertion follows from Theorem~\ref{thm:AlgDim:TAV}.

Assume next that $k \leq n-2$. There exists a tropical abelian variety $X_1$ of dimension $k$. Since $n-k \geq 2$, Example~\ref{eg:lin:indep:1} gives a real torus $X_2$ of dimension $n-k$ such that $a^{\mathrm{trop}}(X_2) = 0$. We set $X \colonequals X_1 \times X_2$. By Corollary~\ref{cor:additive:alg:dim}, we have $\dim(X) = n$ and $a^{\mathrm{trop}}(X) = k$. 

Finally, assume that $k = n-1$. Since $n-2 \geq 0$, there exists a tropical abelian variety $X_1^\prime$ of dimension $n-2$. By Example~\ref{eg:lin:indep:2}, there exists a real torus $X_2^\prime$ of dimension $2$ such that $a^{\mathrm{trop}}(X_2^\prime) = 1$. We set $X^\prime \colonequals X_1^\prime \times X_2^\prime$. By Corollary~\ref{cor:additive:alg:dim}, we have $\dim(X^\prime) = n$ and $a^{\mathrm{trop}}(X^\prime) = n-1$. This completes the proof.
\QED

\appendix
\section{Remarks on meromorphic functions on polyhedral spaces}
\label{sec:appendix}

\subsection{Compactness assumption}
\label{subsec:appendix:PA}
For a connected complex manifold $Z$, let $\mathcal{M}(Z)$ denote its (meromorphic) function field. If $Z$ is noncompact, then $\mathcal{M}(Z)$ can have infinite transcendence degree over $\CC$. For example, if $Z = \CC$, then it is easy to see that for any $N \geq 1$, 
\[
\exp(z), \quad \exp(z^2), \quad \ldots, \quad \exp(z^N)
\]
are algebraically independent over $\CC$. 

The next proposition shows that without the compactness assumption on a polyhedral space $X$, the semifield $\mathcal{M}^{\mathsf{e}}(X)$ can similarly be too ``large'' with respect to algebraic independence. 
 
\begin{Proposition}
\label{prop:PA}
Let $\Gamma = [0, +\infty)$. Then for any $N \geq 1$, there exist $f_1, \ldots, f_N \in \mathcal{M}^{\mathsf{e}}(\Gamma)^{\times}$ that are tropically algebraically independent. 
\end{Proposition}

\Proof
For integers $n, m$ with $1 \leq n \leq N$ and $m \geq 1$, we define an integral affine function $\lambda_{n,m}$ on $\Gamma$ by
\[
\lambda_{n,m}(x) = m^n(x - m + 1) + \sum_{j=1}^{m-1} j^n.
\]
We set $f_n \colonequals \max_{m \in \ZZ_{\geq 1}} \lambda_{n,m}$ on $\Gamma$. By construction, $-f_n$ is concave on $\Gamma$.

Fix $n$ with $1 \leq n \leq N$. Since the slope $m^n$ of $\lambda_{n,m}$ is strictly increasing in $m$ and $\lambda_{n,m}(m) = \lambda_{n,m+1}(m)$ for any $m \in \ZZ_{\geq 1}$, 
we have $\lambda_{n,m}(x) \geq \lambda_{n,m+1}(x)$ on $x \in [0, m]$ and 
$\lambda_{n,m}(x) \leq \lambda_{n,m+1}(x)$ on $x \in [m, +\infty)$. It follows that 
for any $x \in [m-1, m]$, we have 
\[
\lambda_{n,1}(x) \leq \lambda_{n,2}(x) \leq \cdots 
\leq \lambda_{n,m}(x) \geq \lambda_{n,m+1}(x) \geq  \lambda_{n,m+2}(x) \geq \cdots.
\]
Thus $f_n = \lambda_{n,m}$ on $[m-1, m]$ for any $m \in \ZZ_{\geq 1}$. In particular, $f_n$ is integral affine with slope $m^n$ on $[m-1, m]$. Because $-f_n$ is 
locally the minimum of at most two integral affine functions,
we have $-f_n \in \OO_{\Gamma}(\Gamma)$, and thus $f_n \in \mathcal{M}^{\mathsf{e}}(\Gamma)^{\times}$.

Suppose for contradiction that there exist $K \geq 2$, $u_1, \ldots, u_K \in \ZZ^N$, and $v_1, \ldots, v_K \in \RR$ with $u_k \neq u_\ell$ for any $1 \leq k \neq \ell \leq K$   such that, if we write $u_k = (u_{k1}, \ldots, u_{kN})$ with $u_{kn} \in \ZZ$, then 
\[
\min_{1 \leq k \leq K} \left( u_{k1} f_1(x) + \cdots + u_{kN} f_N(x) + v_k \right)
\]
is attained at least twice at any point $x \in \Gamma$. For each $k$ with $1 \leq k \leq K$, the function $\varphi_k \colonequals u_{k1} f_1 + \cdots + u_{kN} f_N + v_k$ is integral affine on $[m-1, m]$ for any $m \in \ZZ_{\geq 1}$. Set 
\[
D \colonequals \left\{(k, \ell) \in \ZZ^2 \mid 1 \leq k < \ell \leq K\right\}. 
\] 
Then for each $m \in \ZZ_{\geq 1}$, there exist a closed subinterval $I_m \subseteq [m-1, m]$ of positive length and $(k, \ell) \in D$ such that $\varphi_k = \varphi_{\ell}$ on $I_m$. Comparing slopes on $I_m$, we have 
\[
u_{k1} m + u_{k2} m^2 + \cdots + u_{kN} m^N = u_{\ell 1} m + u_{\ell 2} m^2 + \cdots + u_{\ell N} m^N.
\]
Since $D$ is finite and $\ZZ_{\geq 1}$ is infinite, there exists $(k_0, \ell_0) \in D$ such that
\[
u_{k_0 1} m + u_{k_0 2} m^2 + \cdots + u_{k_0 N} m^N = u_{\ell_0 1} m + u_{\ell_0 2} m^2 + \cdots + u_{\ell_0 N} m^N
\]
holds for infinitely many $m \in \ZZ_{\geq 1}$. However, since $u_{k_0} \neq u_{\ell_0}$, the polynomial $(u_{k_0 1} - u_{\ell_0 1}) X + (u_{k_0 2} - u_{\ell_0 2}) X^2 + \cdots + (u_{k_0 N} - u_{\ell_0 N}) X^N$ in $X$ is nonzero, 
and it has only finitely many roots. This is a contradiction. Thus the proof is complete.
\QED

\subsection{Tropical transcendence degrees of the meromorphic function semifields}
\label{subsec:appendix:bump}

In this subsection, we prove that $\mathrm{t.d}(\mathcal{M}(X)) \geq \dim(X)$ for any polyhedral space $X$. Combined with Proposition~\ref{prop:aX:leq:dimX}, this establishes the equality $\mathrm{t.d}(\mathcal{M}(X)) = \dim(X)$ stated in Remark~\ref{remark:Mc1}.

The following lemma shows high flexibility of meromorphic functions on polyhedral spaces, which will be key to our argument. We keep the notation in Subsections~\ref{subsec:generic:points} and~\ref{subsec:f:points}. 

\begin{Lemma} \label{lemma:bump:function:0}
Let $X$ be a polyhedral space of dimension $n$, let $p \in X_{\mathrm{gen}}$ be a generic point with $\dim_p(X) = n$, and let $U \subseteq X_{\mathrm{f}}$ be an open neighborhood of $p$ in $X_{\mathrm{f}}$. Then for any $\lambda \in (T_p^{\ast} X)_\ZZ$, there exists an $\RR$-valued meromorphic function $f\colon X_{\mathrm{f}} \to \RR$ on $X$ that is locally integral affine on some neighborhood of $p$ with linear part $\lambda$ and is identically $0$ outside $U$.
\end{Lemma}

\Proof
We take a chart $\alpha\colon V \to X$ such that $p \in \alpha(V) \subseteq U$. Since $p \in X_{\mathrm{gen}}$, we may take $V$ to be an open subset of $\RR^n$. Further, translating if necessary, we may also assume that $0 \in V$ and $\alpha(0) = p$. We identify the tangent space $T_0 V$ with $\RR^n$. 

Under the identification $T_0 V = \RR^n$, we have $T_0^{\ast} V \colonequals (\RR^n)^\ast = \Hom(\RR^n, \RR)$ and $(T_0^{\ast} V)_\ZZ = (\ZZ^n)^\ast = \Hom(\ZZ^n, \ZZ)$. The integral structure on $T_0 V = \RR^n$ is determined by $(\ZZ^n)^\ast$. We take $\lambda_1, \ldots, \lambda_n \in (T_0^{\ast} V)_\ZZ$ 
with $\lambda_1 = \alpha^{\ast}(\lambda)$ such that $\lambda_1, \ldots, \lambda_n$ are $\ZZ$-linearly independent. Note that $\lambda_i$ can be regarded as an $\RR$-linear function on $\RR^n$ via $(\ZZ^n)^\ast  \subseteq (\RR^n)^\ast$. 

For any $\epsilon > 0$, we define $\RR$-valued functions $\psi_{\epsilon}$ and $\Psi_\epsilon$ on $\RR^n$ to be 
\begin{align*}
\psi_{\epsilon} &\colonequals \min\{\lambda_1, -\lambda_1, \ldots, \lambda_n, -\lambda_n\} + \epsilon,
\\
\Psi_\epsilon &\colonequals \max\{\psi_{\epsilon}, 0\}.
\end{align*}
We also set
\[
W_{\epsilon} \colonequals \{x \in \RR^n \mid \psi_{\epsilon}(x) \geq 0\} = 
\overline{\{x \in \RR^n \mid \Psi_{\epsilon}(x) \neq 0\}} = \Supp(\Psi_\epsilon) \subseteq \RR^n.
\]
Since $\psi_{\epsilon}$ is concave on $\RR^n$, $W_{\epsilon}$ is convex in $\RR^n$. Further, since $\lambda_1, \ldots, \lambda_n$ form a basis of $(\RR^n)^\ast$, $W_{\epsilon}$ is a compact neighborhood of $0$ in $\RR^n$ for every $\epsilon > 0$, and its diameter converges to $0$ as $\epsilon \to 0+$. It follows that we can fix $\epsilon > 0$ sufficiently small so that $W_{\epsilon} \subseteq V$. 

Since $\lambda_1, \ldots, \lambda_n$ are $\RR$-linearly independent, there exists $\mathsf{v} \in \RR^n$ such that $\lambda_2(\mathsf{v}) = \cdots = \lambda_{n}(\mathsf{v}) = 0$ and $\lambda_1(\mathsf{v}) < 0$. Scaling $\mathsf{v}$ if necessary, we may assume that $\mathsf{v}$ lies in the interior $W_{\epsilon}^{\circ}$ of $W_{\epsilon}$. Then $\psi_{\epsilon} = \Psi_{\epsilon} = \lambda_1 + \epsilon$ on a sufficiently small neighborhood $V_1 \subseteq W_{\epsilon}$ of $\mathsf{v}$. 

We claim that
\begin{equation} 
\label{align:equal:Psi:lambda1}
\Psi_{\epsilon}(t \mathsf{w}) - \epsilon = \lambda_1(t \mathsf{w})
\end{equation}
for any $\mathsf{w} \in V_1$ and $t \in (0, 1)$. 
Indeed, for any $\mathsf{w} \in V_1 \subseteq W_{\epsilon}$ and $t \in (0, 1)$, we have $\psi_{\epsilon}(t \mathsf{w}) - \epsilon = t(\psi_{\epsilon}(\mathsf{w}) - \epsilon)$. 
Since $\psi_{\epsilon}(\mathsf{w}) - \epsilon$ is nonnegative, so is $\psi_{\epsilon}(t \mathsf{w}) - \epsilon$ by this equality. Then $\Psi_{\epsilon}(t \mathsf{w}) - \epsilon = \psi_{\epsilon}(t \mathsf{w}) - \epsilon = t(\psi_{\epsilon}(\mathsf{w}) - \epsilon) = \lambda_1(t \mathsf{w})$. Thus we obtain the claim. 

For each $t \in (0, 1)$, we set $V_t \colonequals t V_1 = \{t \mathsf{w} \in \RR^n \mid \mathsf{w} \in V_1\}$. Since $V_1 \subseteq W_{\epsilon}$, $0 \in W_{\epsilon}$, and $W_{\epsilon}$ is convex, we have $V_t \subseteq W_{\epsilon}$. Then  \eqref{align:equal:Psi:lambda1} shows that $\Psi_{\epsilon} - \epsilon = \lambda_1$ on $V_t$.

Since $W_{\epsilon}$ is a compact subset of the open set $V \subseteq \RR^n$, there exists $t_0 \in (0, 1)$ such that $W_{\epsilon} - t_0 \mathsf{v} \subseteq V$. Define the translate $\Phi_{\epsilon}\colon \RR^n \to \RR$ by $\Phi_\epsilon(x) \colonequals \Psi_\epsilon(x + t_0 \mathsf{v})$ for all $x \in \RR^n$. Then
\[
\Supp(\Phi_\epsilon) = W_{\epsilon} - t_0 \mathsf{v} \subseteq V.
\]
Further, $\Phi_\epsilon$ is integral affine on $V_{t_0} - t_0 \mathsf{v}$ with linear part $\lambda_1$. It follows that the pushforward $(\alpha^{-1})^{\ast}(\Phi_\epsilon)$ on $\alpha(V)$ has compact support $\alpha(W_{\epsilon} - t_0 \mathsf{v}) \subseteq \alpha(V) \subseteq U$ and thus extends by zero to an $\RR$-valued function $f$ on $X_{\mathrm{f}}$ such $\alpha^{\ast}(f) = \Phi_{\epsilon}$ on $V_{t_0} - t_0 \mathsf{v}$. By construction, $f$ is a meromorphic function on $X$. 
Further, $f$ is locally integral affine on $\alpha(V_{t_0} - t_0 \mathsf{v})$ with linear part $\lambda$, and $\alpha(V_{t_0} - t_0 \mathsf{v})$ is an open neighborhood of $p = \alpha(0)$ in $U$. This completes the proof. 
\QED

\begin{Remark}
Let $p \in X_{\mathrm{gen}}$ and let $U \subseteq X$ be a neighborhood of $p$. The proof of Lemma~\ref{lemma:bump:function:0} shows that there exist an open neighborhood $W$ of $p$ in $X$ with $W \subseteq U_{\mathrm{gen}}$ and a meromorphic function $f \in \mathcal{M}(X)$ such that its restriction to $X_{\mathrm{f}}$ is a nonconstant $\RR$-valued function with 
$\rest{f}{X_{\mathrm{f}} \setminus W} \equiv 0$.
\QEND
\end{Remark}

\begin{Proposition} \label{prop:full-M:t.d}
Let $X$ be a polyhedral space. Then $\mathrm{t.d}(\mathcal{M}(X)) \geq \dim(X)$. 
\end{Proposition}

\Proof
Set $n \colonequals \dim(X)$ and choose a generic point $p \in X_{\mathrm{gen}}$
with $\dim_p(X) = n$. We take $\ZZ$-linearly independent integral linear forms $\lambda_1, \ldots, \lambda_n \in (T_p^{\ast} X)_\ZZ$. By Lemma~\ref{lemma:bump:function:0}, for each $i = 1, \ldots, n$, there exists $f_i \in \mathcal{M}(X)$ that is locally integral affine on some neighborhood of $p$ with linear part $\lambda_i$. Since $\lambda_1, \ldots, \lambda_n$ are $\ZZ$-linearly independent, Lemma~\ref{lemma:sufficient:alg-indep} implies that $f_1, \ldots, f_n$ are algebraically independent. This completes the proof.
\QED

\begin{Corollary}
\label{prop:bump}
There exists a compact irreducible polyhedral space $X$ such that $\mathcal{M}^{\mathsf{e}}(X) \neq \mathcal{M}(X)$.
\end{Corollary}

\Proof
By Example~\ref{eg:lin:indep:1}, there exists a real torus $X$ such that $\dim(X) \geq 2$ and $\mathrm{t.d}(\mathcal{M}^{\mathsf{e}}(X)) = 0$. On the other hand, Proposition~\ref{prop:full-M:t.d} gives $\mathrm{t.d}(\mathcal{M}(X)) \geq 2$. Thus $\mathcal{M}^{\mathsf{e}}(X) \neq \mathcal{M}(X)$.
\QED


\begin{thebibliography}{MMM99}

\bibitem[AP20+]{AP20+}
Amini, Omid; Piquerez, Matthieu, 
\emph{Tropical Clemens--Schmid sequence and existence of tropical cycles with a given cohomology class}, 
arXiv:2012.13142. 

\bibitem[BG84]{BG84}
Robert, Bieri; J.R.J. Groves, \emph{The geometry of the set of characters induced
by valuations}, J. Reine Angew. Math. {\bf 347} (1984), 168--195.

\bibitem[BBS22]{BBS}
Botero, Ana Maria; Burgos, Jos\'e Ignacio Gil; Sombra, Martin, 
\emph{Convex analysis on polyhedral spaces}, 
Math. Z. {\bf 301} (2022), no. 2, 1631--1674. 

\bibitem[EKL06]{EKL06}
Manfred, Einsiedler; Mikhail, Kapranov; Douglas, Lind, 
\emph{Non-archimedean amoebas and
tropical varieties}, J. Reine Angew. Math. {\bf 601} (2006), 139--157.

\bibitem[Fu21]{F21}
Fujino, Osamu,
\emph{Minimal model theory for log surfaces in Fujiki's class $\mathcal{C}$},
Nagoya Math. J. {\bf 244} (2021), 256--282.

\bibitem[GS23a]{GS23a}
Gross, Andreas; Shokrieh, Farbod, 
\emph{A sheaf-theoretic approach to tropical homology}, 
J. Algebra {\bf 635} (2023), 577--641.

\bibitem[GS23b]{GS23b}
Gross, Andreas; Shokrieh, Farbod, 
\emph{Tautological cycles on tropical Jacobians}, 
Algebra Number Theory {\bf 17} (2023), no. 4, 885--921.

\bibitem[Gu13]{Gubler}
Gubler, Walter, 
\emph{A guide to tropicalizations. Algebraic and combinatorial aspects of tropical geometry}, 125--189, Contemp. Math., {\bf 589}, 
Amer. Math. Soc., Providence, RI, 2013. 

\bibitem[Ha77]{Ha}
Hartshorne, Robin,  
Algebraic geometry. Graduate Texts in Mathematics, No. 52. 
{\em Springer-Verlag, New York-Heidelberg}, 1977. {\rm xvi}+496 pp. 

\bibitem[Hu05]{Huy}
Huybrechts, Daniel, 
Complex geometry. An introduction. Universitext. 
\emph{Springer-Verlag, Berlin}, 2005. xii+309 pp. 

\bibitem[JRS18]{JRS18}
Jell, Philipp; Rau, Johannes; Shaw, Kristin, 
\emph{Lefschetz $(1,1)$-theorem in tropical geometry} \'Epijournal G\'eom. Alg\'ebrique {\bf 2} (2018), Art. 11, 27 pp. 

\bibitem[JP14]{JP14}
Jensen, David; Payne, Sam, 
\emph{Tropical independence I: Shapes of divisors and a proof of the Gieseker-Petri theorem},  Algebra Number Theory {\bf 8} (2014), no. 9, 2043--2066. 

\bibitem[JP16]{JP16}
Jensen, David; Payne, Sam, 
\emph{Tropical independence II: The maximal rank conjecture for quadrics}, 
Algebra Number Theory {\bf 10} (2016), no. 8, 1601--1640.

\bibitem[JSS19]{JSS19}
Jell, Philipp; Shaw, Kristin; Smacka, Jascha, 
\emph{Superforms, tropical cohomology, and Poincar\'e duality}, 
Adv. Geom. {\bf 19} (2019), no. 1, 101--130. 

\bibitem[Mi18]{Mi18}
Mikami, Ryota, A Tropical Characterization of Algebraic Subvarieties
of Toric Varieties over Non-Archimedean Fields, J. Math. Sci. Univ. Tokyo
{\bf 25} (2018), 129--147.

\bibitem[Mi06]{Mi06}
Mikhalkin, Grigory, 
\emph{Tropical geometry and its applications}, 
International Congress of Mathematicians. Vol. II, 827--852, 
Eur. Math. Soc., Z\"urich, 2006. 

\bibitem[MR]{MRbook}
Mikhalkin, Grigory; Rau, Johannes, \emph{Tropical geometry}, book in preparation, available at \url{https://www.math.uni-tuebingen.de/user/jora/downloads/main.pdf}.

\bibitem[MZ08]{MZ08}
Mikhalkin, Grigory; Zharkov, Ilia, 
\emph{Tropical curves, their Jacobians and theta functions, Curves and abelian
varieties}, 
203--230, Contemp. Math., {\bf 465}, Amer. Math. Soc., Providence, RI, 2008.

\bibitem[MZ14]{MZ14}
Mikhalkin, Grigory; Zharkov, Ilia, 
\emph{Tropical eigenwave and intermediate Jacobians}, 
Homological mirror symmetry and tropical geometry, 309--349, 
Lect. Notes Unione Mat. Ital., 15, Springer, Cham, 2014., 

\bibitem[Sh13]{Sh13}
Shaw, Kristin, \emph{A tropical intersection product in matroidal fans}, SIAM Journal on Discrete Mathematics {\bf 27} (2013), 459--491.

\bibitem[Su21]{Su21}
Sumi, Ken. 
\emph{Tropical theta functions and Riemann-Roch inequality for tropical Abelian surfaces}, Math. Z. {\bf 297} (2021), no. 3-4, 1329--1351.

\end{thebibliography}
\end{document}